\documentclass{amsart} 
\usepackage[left=1.3in, right=1.2in, top=1in, bottom=1in, includefoot]{geometry}

\usepackage{pgfplots}
\pgfplotsset{compat=1.16}
\usepackage{adjustbox}
\usepackage{float}

\usepackage{soul,xcolor}
\usepackage{bbm}

\usepackage{dsfont}

\usepackage{amsmath}
\usepackage{amsfonts}
\usepackage{amssymb}

\usepackage{amssymb}
\usepackage{enumitem}
\usepackage{comment}

\usepackage[nocompress]{cite}

\usepackage{hyperref}

\hypersetup{
	colorlinks   = true, 
	urlcolor     = blue, 
	linkcolor    = blue, 
	citecolor   = red 
}

\usepackage{caption}
\usepackage{todonotes}

\newtheorem{thm}{Theorem}[section]
\newtheorem{prop}[thm]{Proposition}
\newtheorem{lem}[thm]{Lemma}
\newtheorem{cor}[thm]{Corollary}

\theoremstyle{definition}
\newtheorem{definition}[thm]{Definition}

\DeclareRobustCommand{\gobblefive}[5]{}

\theoremstyle{remark}

\newtheorem{remark}[thm]{Remark}

\numberwithin{equation}{section}

\newcommand{\R}{\mathbb{R}}  
\newcommand{\N}{\mathbb{N}}  
\newcommand{\Z}{\mathbb{Z}}

\def \epsilon {\varepsilon}

\usepackage{float}
\usepackage{amsmath}
\usepackage{amssymb} 
\usepackage{mathtools}
\usepackage{mathabx}

\newcommand\norm[1]{\lVert#1\rVert}
\renewcommand\d{\:\mathrm{d}}

\newcommand{\scalarprod}[2]{\big({#1},{#2}\big)}

\newcommand{\jbrack}[1]{\langle{#1}\rangle}

\newcommand\bfu{{\mathbf u}}
\newcommand\bfU{{\mathbf U}}

\newcounter{rtaskno}

\newcounter{rsubtaskno}

\usepackage{scrextend}

\usepackage{xcolor}
\definecolor{green}{rgb}{0.01, 0.75, 0.24}
\definecolor{aqua}{rgb}{0.0, 0.44, 1.0}

\usepackage[scr=boondox]  
           {mathalpha}

\begin{document}
	 
	\title[Improved existence time for nonlinear dispersive equations and systems]{Improved existence time for nonlinear dispersive equations and systems} 


\author[B. Melinand]{Benjamin Melinand}
\address{Institut de Recherche Mathématique avancée, UMR 7501, Université de Strasbourg et CNRS, 7 rue René Descartes, 67000
Strasbourg, France}
\email{melinand@unistra.fr}

\author[N. S. Taki]{Nadia Skoglund Taki}
\address{Department of Mathematics\\ University of Bergen\\ Postbox 7800\\ 5020 Bergen\\ Norway}
\email{Nadia.Taki@uib.no}




\date{\today}

\begin{abstract}
We show how to enhance the existence time of many shallow water asymptotic models beyond the hyperbolic timescale. To do so we use tame energy estimates together with standard Strichartz estimates. We consider a shallow water regime where two small parameters are involved: the shallowness parameter $\mu$ and the nonlinearity parameter $\epsilon$. For many one dimensional scalar models we prove a lifespan of order $\mu^{\frac13} \epsilon^{-\frac43}$. Then we study a class of fully symmetric abcd Boussinesq systems and obtain in the two dimensional case and most favorable case, a lifespan of order $\max(\epsilon^{-\frac43},\mu^{\frac12} \epsilon^{-2} \log^{-1}(\mu^{\frac12} \epsilon^{-2}))$. Finally we study the two dimensional classical Boussinesq system and also obtain a lifespan of order $\max(\epsilon^{-\frac43},\mu^{\frac12} \epsilon^{-2} \log^{-1}(\mu^{\frac12} \epsilon^{-2}))$.
\end{abstract}


\maketitle

\section{Introduction}\label{sec:intro}

\subsection{General setting}\label{sec:intro_gen}
We consider a general class of nonlinear dispersive models of the form
\begin{equation}\label{eq:gen_sys}
    \partial_t U + \mathcal{L}_\mu(D) U + \epsilon F (U,\nabla U) = 0,
\end{equation}
where $\epsilon$ and $\mu$ are small parameters describing the nonlinear and dispersive effects, respectively. Here, $\mathcal{L}_\mu(D)$ is a linear dispersive operator and $F(U,\nabla U)$ is a quadratic nonlinearity. We assume that $n=1$ or $2$ and $x \in \R^{n}$. Models of the form \eqref{eq:gen_sys} we have in mind are derived as an asymptotic expansion from the water waves equations, which often simplifies its analysis or numerical study. These asymptotic models approximate the dynamics of the original system in the regime characterized by two nondimensionalized parameters: the nonlinearity parameter $\epsilon$ and the shallowness parameter $\mu$ defined by
\begin{align*}
     \epsilon=\frac{\mathtt{a}}{H} \ \ \ \  \  \text{ and }  \ \ \ \ \ \mu = \frac{H^2}{\lambda^2} ,
\end{align*}
where $\mathtt{a}$ is the typical amplitude of the wave, $H$ is the still water depth, and $\lambda$ is the typical wavelength. All models we have in mind are typically derived in the \emph{long wave} regime
\[ 
\mathcal{R}_{\mathrm{LW}} := \left\{ (\epsilon,\mu) \in (0,1]^2 : \epsilon \lesssim \mu \right\} .
\]

A simple example of \eqref{eq:gen_sys} is the scalar dispersive equation of the form
\begin{align}\label{eq:gen_whit}
    \partial_t \zeta +\frac{1}{\sqrt{\mu}} \varphi(\sqrt{\mu} D) \partial_x \zeta + \epsilon \zeta \partial_x \zeta =0
\end{align}
where $\varphi$ is a smooth enough even function on $\R^{\ast}$. We define in the following $\psi$ through $\psi(\xi) = \varphi(\xi)\xi$. There are several well-known models that satisfy such a form. One example is the Whitham equation
\[
\partial_{t} \zeta + \sqrt{\frac{\tanh(\sqrt{\mu} D)}{\sqrt{\mu} D}} \partial_{x} \zeta + \epsilon \zeta \partial_{x} \zeta  = 0
\]
which is \eqref{eq:gen_whit} for $\varphi(y) = \frac{\tanh(y)}{y}$. We also have in mind the Ostrovsky equation (with negative dispersion)
\[
\partial_{t} \zeta + \mu \partial_{x}^{3} \zeta + \epsilon \zeta \partial_{x} \zeta  = \frac{1}{\mu} \partial_{x}^{-1} \zeta.
\]
where in that case $\varphi(y) = -y^2 + \frac{1}{y^2}$. Our main goal is to extend and improve the previous works by the second author \cite{PSTT_2026}.

Another example of \eqref{eq:gen_sys} is a new class of fully symmetric {\it abcd} Boussinesq systems modelling surface water waves given by 
 \begin{equation}
    \label{eq:abcd}
    \left\lbrace
    \begin{array}{l}
    (1-b \mu \Delta) \zeta_t + \nabla \cdot {\bf u} + a \mu \Delta \nabla \cdot {\bf u} + \epsilon {\bf u} \cdot \nabla \zeta + \frac{\epsilon}{2} \zeta \nabla \cdot {\bf u} = 0,\\
    (1-d \mu \nabla \nabla \cdot) {\bf u}_t + \nabla \zeta + a \mu \nabla \Delta \zeta + \epsilon ({\bf u} \cdot \nabla) {\bf u} + \frac{\epsilon}{2} \zeta \nabla \cdot \zeta = 0.
    \end{array}\right.
    \end{equation}
Here, ${\bf u}$ is an approximation of the horizontal velocity taken at a constant depth and $\zeta$ an approximation of the deviation of the free surface from its equilibrium. The constants $a$, $b$, and $d$ are modeling parameters satisfying the constraint $a \leq 0$, $b \geq 0$, $d \geq 0$. We provide a derivation of those asymptotic models in Appendix \ref{sec:derivationFSabcd}.

\subsection{Main results}
In this work, we study the lifespan of solutions to the general dispersive equation \eqref{eq:gen_whit} or System \eqref{eq:abcd} with dependence on the small parameters $\epsilon$ and $\mu$. To be precise, when $n=1$ we prove the wellposedness for solutions to \eqref{eq:gen_whit} and \eqref{eq:abcd} on a timescale that is of order $\epsilon^{-1} \mu^{\theta} \epsilon^{-\theta}$ where $\theta>0$ is equal to $\tfrac{1}{3}$ in many cases. Meanwhile when $n=2$ we obtain for \eqref{eq:abcd} in the most favorable case a timescale of order $\mu^\frac{1}{2}\epsilon^{-2} \log^{-1}(\mu^\frac{1}{2}\epsilon^{-2})$. We also provide in that case a timescale independent of $\mu$, that is, of order $\epsilon^{-\frac{4}{3}}$. The method relies on energy estimates combined with Strichartz estimates. We illustrate the techniques for two types of equations/systems, but it can be adapted to other systems of the form \eqref{eq:gen_sys}. 

We begin with the general dispersive equation \eqref{eq:gen_whit}. Denoting $\psi(\xi) = \varphi(\xi)\xi$, we assume that
\begin{equation}\label{psi_assumpt}
\begin{aligned}
&\psi \in \mathcal{C}^{p}(\R^{\ast}) \text{ for some } p \geq 2 \text{  ,  } \psi \text{  is odd  ,  } \displaystyle \sum_{k=2}^{p} |\psi^{(k)}| > 0 \text{  on } \R^{\ast}_{+},\\
&|\psi''(\xi)| \gtrsim |\xi|^{\alpha} \text{  when  } |\xi| \gg 1 \text{  for some  } \alpha \in \R \text{  with  } \alpha \notin \{-2,-1\},\\
&\text{if } p=2 \text{ we also have } |\psi'(\xi) - l | \sim |\xi|^{\alpha+1} \text{  when  } |\xi| \gg 1 \text{  for some  } l \in \R,\\
&|\psi''(\xi)| \sim |\xi|^{\beta} \text{  when  } |\xi| \ll 1 \text{  for some  } \beta \leq 4 \text{  with  } \beta \notin \{-2,-1\},\\
&\text{if } p=2 \text{ we also have } |\psi'(\xi) - k | \sim |\xi|^{\beta+1} \text{  when  } |\xi| \ll 1 \text{  for some  } k \in \R.
\end{aligned}
\end{equation}

\begin{remark}
The previous assumptions are made so that all asymptotic water wave models we have in mind satisfy them.
\end{remark}

\begin{thm}\label{thm:main_w}
    Assume that $\psi$ satisfies \eqref{psi_assumpt}. Let $M>0$. Let $s \geq \max \left( \frac{p-2-\alpha}{p} , \frac{p-2-\beta}{p} , 0 \right) + 2$ and $\zeta_0 \in H^s(\R)$ with $\| \zeta_{0} \|_{H^{s}} \leq M$. Let $\epsilon,\mu \in (0,1]$. Then there exists a constant $c>0$ that only depends on $M$ and $s$ and a positive time 
    \begin{align} \label{T_eps_mu}
        T_{\epsilon,\mu}= c \; \epsilon^{-1} \left( \frac{\mu^{\frac{\beta+1}{2}}}{\epsilon}\right)^{\frac{1}{2p-1}}
    \end{align}
    such that \eqref{eq:gen_whit}   has a unique solution 
    \begin{align*}
       \zeta \in C([0,T_{\epsilon,\mu}];H^s(\R))
    \end{align*}
    satisfying the initial condition $\zeta(0) = \zeta_0$. Moreover,
    \begin{align*}
        \sup_{t\in[0,T_{\epsilon,\mu}]} \norm{\zeta(t)}_{H^s_x} \lesssim \norm{\zeta_0}_{H^s_x}.
    \end{align*}
    Further, there exists a neighborhood $\mathcal{U}$ of $\zeta_0$ in $H^s(\R)$ such that the flow map
    \begin{align*}
        F_{\epsilon,\mu} : \mathcal{U} \rightarrow C([0,\frac{T_{\epsilon,\mu}}{2}];H^s(\R)), \ \ \ \ \zeta_0 \mapsto \zeta
    \end{align*}
    is continuous.
\end{thm}

    The Whitham equation
\[
\partial_{t} \zeta + \sqrt{\frac{\tanh(\sqrt{\mu} D)}{\sqrt{\mu} D}} \partial_{x} \zeta + \epsilon \zeta \partial_{x} \zeta  = 0
\]    
is a first example of application of Theorem \ref{thm:main_w}. In that case $(\alpha,\beta,p)=(-\frac32,1,2)$ and we obtain a lifespan of order $\epsilon^{-1} (\mu/\epsilon)^{\frac{1}{3}}$. In comparison, in the recent work \cite{PSTT_2026}, the second author together with Pilod, Selberg and Tesfahun obtained an existence time of order $\epsilon^{-1}(\mu/\epsilon)^{\frac{1}{4}^-}$ for the solution to the Whitham equation, but with a lower regularity $s>\frac{13}{8}$. Note finally that in \cite{Ehrnstrom2022}, they obtain thanks to a normal form a larger time that is, in our framework, $T\sim \epsilon^{-1} (\mu/\epsilon)$.

\medskip

   The Ostrovsky equation (with negative dispersion) 
\[
\partial_{t} \zeta + \epsilon \zeta \partial_{x} \zeta + \mu \partial_{x}^{3} \zeta = \frac{1}{\mu} \partial_{x}^{-1} \zeta
\]    
is a second example of application of Theorem \ref{thm:main_w}. This equation is known to be wellposed in $H^{s}(\R)$ for any $s \geq -\frac34$, see for instance \cite{IM_2006,LHY_2015}. Here $\psi''$ vanishes on $\R^{\ast}_{+}$ but not $|\psi''|+|\psi'''|$ so that in that case $(\alpha,\beta,p)=(1,-3,3)$. We obtain a lifespan of order $\epsilon^{-1} (\mu \epsilon)^{-\frac{1}{5}}$. Note that in that case a normal form transformation seems complicated to achieve since the resonant set is large\footnote{Note that for $y>0$ small enough we have $\left(\sqrt[4]{\frac{1-y^{2}-y}{3y^2 (1-y)^2}}, y \sqrt[4]{\frac{1-y^{2}-y}{3y^2 (1-y)^2}} \right) \in \{ (\xi,\eta) \in \R^{2}: \psi(\xi-\eta) + \psi(\eta) = \psi(\xi) \}$ where $\psi$ is here $\psi(y) = -y^{3}+\frac{1}{y}$.}.

\medskip

The fifth order KdV equation
\[
\partial_{t} \zeta + \epsilon \zeta \partial_{x} \zeta + \mu^2 \partial_{x}^{5} \zeta = 0
\]    
is a third example of application of Theorem \ref{thm:main_w}. In that case $(\alpha,\beta,p)=(3,3,2)$ and we obtain a lifespan of order $\epsilon^{-1} (\mu^2/\epsilon)^{\frac{1}{3}}$.

\medskip

To state the result for the Boussinesq systems \eqref{eq:abcd} we have to define the solution space. 
\begin{definition}
    For $s\in \R$ and $\mu \in (0,1]$, we denote $X^s_\mu(\R^n)$ as the solution space with the norm
\begin{equation}\label{eq:energy_func_abcd}
     \| (\zeta,\bfu) \|_{X^{s}_{\mu}}^{2} = \int_{\R^{n}}  \Big( J^s \zeta \Big)^2 + \mu b \left| J^s \nabla \zeta \right|^2 + \int_{\R^{n}}  \left| J^s \bfu \right|^2 + \mu d \left| J^s \nabla \cdot \bfu \right|^2.
\end{equation}
\end{definition}
Then for System \eqref{eq:abcd} we refer to $\psi$ as 
\begin{equation}\label{abcd_phase}
\psi(y) = y \frac{1-ay^2}{\sqrt{(1+by^2)(1+dy^2)}}.
\end{equation}

Note that in that case $\psi$ satisfies Assumptions \eqref{psi_assumpt}. We note that $\beta=1$ if $2a+b+d \neq 0$ whereas $\beta=3$ if $2a+b+d = 0$ (and $k=\psi'(0)$ in both cases). The different values of $\alpha$ and $l$ depending on the cases are gathered in Table \ref{table_value_alplha_psi_abcd}.

\begin{table}[!h]
\centering
\begin{tabular}{|c|c|c|}
  \hline
  & $l$ & $\alpha$ \\\hline
  $b=d=0$, $a<0$ & $0$ & $1$ \\\hline
  $bd=0$, $b+d>0$, $a < 0$ & $0$ & $0$ \\\hline
  $bd=0$, $b+d>0$, $a = 0$ & $0$ & $-4$ \\\hline
  $bd \neq 0$, $a = 0$ & $0$ & $-3$ \\\hline
  $abd \neq 0$, $a b+2 bd+ad \neq 0$ & $\sqrt{\frac{a^2}{bd}}$ & $-3$ \\\hline
  $abd \neq 0$, $a b+2 bd+ad = 0$  & $\sqrt{\frac{a^2}{bd}}$ & $-5$ \\\hline
\end{tabular}
\caption{Values of $\alpha$ and $l$ for the phase \eqref{abcd_phase}.}
\label{table_value_alplha_psi_abcd}
\end{table}
We refer to Section \ref{sec:vanish_derivative_abcd_phase}  for more details. We begin with a one dimensional result.

\begin{thm}\label{thm:wellposedness_sys1dabcd}
    Let $n=1$ and $a,b,d \in \R^{3}$ be such that $a \leq 0$, $b,d \geq 0$ and $(b,d) \neq (-a,-a)$. Define $\alpha$ through Table \ref{table_value_alplha_psi_abcd}. Define $\theta = 1$ if $2a + b + d \neq 0$ and $\theta = 2$ else. Define $p$ as:
    \begin{itemize}
    \item $p=3$ if $bd=0$ and $a(2a+b+d)<0$ or if $bd \neq 0$,
    \item $p = \tfrac52$ when $(bd,2a+b+d) = (0,0)$,
    \item $p=2$ else.
    \end{itemize}
    Let $\epsilon,\mu \in (0,1]$. Let $s \geq \max \left( \frac{p-2-\alpha}{p} , 0 \right)+2$, $M>0$ and $(\zeta_0,u_0) \in X^s_\mu(\R)$ with $\| (\zeta_{0},u_{0}) \|_{X^{s}_{\mu}} \leq M$. Then there exists a constant $c>0$ that only depends on $M$ and $s$ and a positive time
    \[
         T_{\epsilon,\mu}= c \epsilon^{-1} \Big(\frac{\mu^{\theta}}{\epsilon}\Big)^{\frac{1}{2p-1}}
    \]
    such that \eqref{eq:abcd} admits a unique solution 
    \begin{align*}
        (\zeta,u) \in C([0,T_{\epsilon,\mu}];X_\mu^s(\R))
    \end{align*}
    satisfying the initial conditions $\zeta(0) = \zeta_0$ and $u(0) = u_0$. Moreover,
    \begin{align*}
        \sup_{t\in[0,T_{\epsilon,\mu}]} \norm{(\zeta,u)(t)}_{X_\mu^s} \lesssim \norm{(\zeta_0,u_0)}_{X_\mu^s}.
    \end{align*}
    Furthermore, the flow map depends continuously on the initial data.
\end{thm}

As a first example of application of our theorem one can for instance consider the following system
\[
    \left\lbrace
    \begin{array}{l}
    \zeta_t + \partial_{x} u  - \mu \partial_{x}^{3} u + \epsilon u \partial_{x} \zeta + \frac{\epsilon}{2} \zeta \partial_{x} u = 0,\\
    (1- \mu \partial_{x}^{2}) u_t + \partial_{x} \zeta - \mu \partial_{x}^{3} \zeta + \epsilon u \partial_{x} u  + \frac{\epsilon}{2} \zeta \partial_{x} \zeta = 0.
    \end{array}\right.
\]
That is System \eqref{eq:abcd} with $a=-1$, $b=0$ and $d=1$. Theorem \ref{thm:wellposedness_sys1dabcd} provides an existence time of order $\epsilon^{-1} (\mu/\epsilon)^{\frac{1}{3}}$.

\medskip

Then we provide three different results when $n=2$. As we will explain in Section \ref{sec:vanish_derivative_abcd_phase} , when $bd \neq 0$, we can define $a_{0} \in (\frac{-bd}{2b+2d},0)$ as the unique solution on $(\frac{-bd}{2b+2d},0)$ of
\[
a_{0}^4(b^2 - bd + d^2) + 2a_{0}^3(b+d)(4b^2 - bd + 4d^2) + 6a_{0}^2bd(2b^2 + bd + 2d^2) + 6a_{0}(b+d)b^2d^2 + b^3d^3 = 0.
\] 
We begin with a statement that provides an existence time that is uniform with respect to $\mu$.

\begin{thm}\label{thm:wellposedness_sys2d_uniform_mu}
    Let $n=2$ and $a,b,d \in \R^{3}$ be such that $a \leq 0$, $b,d \geq 0$ and $(b,d) \neq (-a,-a)$. Define $p=3$ when $bd \neq 0$ and $a=a_{0}$ and $p=2$ else. Define $\alpha$ through Table \ref{table_value_alplha_psi_abcd}. Define $\sigma \in \R$ to be such that $\sigma > 2-\frac1p$ when $a<0$ and $\sigma=\frac{2p-2-\alpha}{p}$ when $a=0$. Let $\epsilon,\mu \in (0,1]$. Let $M>0$ and $(\zeta_0,\bfu_0) \in X^{\sigma+2}_\mu(\R^2)$ with $\| (\zeta_{0},\bfu_{0}) \|_{X^{\sigma +2}_{\mu}} \leq M$ and $\nabla^{\perp} \cdot \bfu_{0} = 0$. Then there exists a constant $c>0$ that only depends on $M$ and $\sigma$ and a positive time
    \[
         T_{\epsilon}= c \epsilon^{-1} \Big(\frac{1}{\epsilon}\Big)^{\frac{1}{2p-1}}
    \]
    such that \eqref{eq:abcd} admits a unique solution 
    \begin{align*}
        (\zeta,\bfu) \in C([0,T_{\epsilon}];X_\mu^{\sigma +2}(\R^{2}))
    \end{align*}
    satisfying the initial conditions $\zeta(0) = \zeta_0$ and $\bfu(0) = \bfu_0$. Moreover,
    \begin{align*}
        \sup_{t\in[0,T_{\epsilon}]} \norm{(\zeta,\bfu)(t)}_{X_\mu^{\sigma +2}} \lesssim \norm{(\zeta_0,\bfu_0)}_{X_\mu^{\sigma +2}}.
    \end{align*}
    Furthermore, the flow map depends continuously on the initial data.
\end{thm}

\noindent Then we provide an existence time in the non optimal case, meaning when $\psi'$ is nonvanishing but $\psi''$ has a zero on $\R^{\ast}_{+}$. 

\begin{thm}\label{thm:wellposedness_sys2d_5/6}
    Let $n=2$ and $a,b,d \in \R^{3}$ be such that $a \leq 0$, $b,d \geq 0$ and $(b,d) \neq (-a,-a)$. Assume that $bd = 0$ and $a \in (-\tfrac{b+d}{2},0)$ or $bd \neq 0$ and $a<a_{0}$. Define $\alpha$ through Table \ref{table_value_alplha_psi_abcd}. Define $\theta = \frac25$ when $2a + b + d \neq 0$ and $\theta = \frac45$ when $2a + b + d = 0$. Define $\sigma \in \R$ to be such that $\sigma = \frac{5 - 2 \alpha}{6}$ when $\alpha =-5$ or $\alpha=-3$ and $\sigma=\frac12$ when $\alpha=0$ Let $\epsilon,\mu \in (0,1]$. Let $M>0$ and $(\zeta_0,\bfu_0) \in X^{\sigma+2}_\mu(\R^2)$ with $\| (\zeta_{0},\bfu_{0}) \|_{X^{\sigma +2}_{\mu}} \leq M$ and $\nabla^{\perp} \cdot \bfu_{0} = 0$. Then there exists a constant $c>0$ that only depends on $M$ and $\sigma$ and a positive time
    \[
         T_{\epsilon,\mu}= c \epsilon^{-1} \Big(\frac{\mu^{\theta}}{\epsilon}\Big)^{\frac57}
    \]
    such that \eqref{eq:abcd} admits a unique solution 
    \begin{align*}
        (\zeta,\bfu) \in C([0,T_{\epsilon,\mu}];X_\mu^{\sigma +2}(\R^{2}))
    \end{align*}
    satisfying the initial conditions $\zeta(0) = \zeta_0$ and $\bfu(0) = \bfu_0$. Moreover,
    \begin{align*}
        \sup_{t\in[0,T_{\epsilon,\mu}]} \norm{(\zeta,\bfu)(t)}_{X_\mu^{\sigma +2}} \lesssim \norm{(\zeta_0,\bfu_0)}_{X_\mu^{\sigma +2}}.
    \end{align*}
    Furthermore, the flow map depends continuously on the initial data.
\end{thm}

\noindent Finally we provide an existence time in the optimal case, meaning when $\psi'$ and $\psi''$ are nonvanishing on $\R^{\ast}_{+}$.

\begin{thm}\label{thm:wellposedness_sys2d_1}
    Let $n=2$ and $a,b,d \in \R^{3}$ be such that $a \leq 0$, $b,d \geq 0$ and $(b,d) \neq (-a,-a)$. Assume that $bd=0$ and $a \in (-\infty,-\tfrac{b+d}{2}] \cup \{0\}$. Define $\alpha$ through Table \ref{table_value_alplha_psi_abcd}. Define $\theta = \frac12$ when $2a + b + d \neq 0$ and $\theta = 1$ when $2a + b + d = 0$. Define $\sigma \in \R$ be such that $\sigma > 3 + 2 \theta$ and $s \geq \max(\sigma,-\alpha+2)$. Let $\epsilon,\mu \in (0,1]$ and assume that $\frac{\epsilon}{\mu^{\theta}} \leq \frac12$. Let $M>0$ and $(\zeta_0,\bfu_0) \in X^{s}_\mu(\R^2)$ with $\| (\zeta_{0},\bfu_{0}) \|_{X^{s}_{\mu}} \leq M$ and $\nabla^{\perp} \cdot \bfu_{0} = 0$. Then there exists a constant $c>0$ that only depends on $M$ and $s$ and a positive time
    \[
         T_{\epsilon,\mu}= c \epsilon^{-1}  \frac{\mu^{\theta}}{\epsilon} \left( \log \left( \frac{\mu^{\theta}}{\epsilon^2} \right) \right)^{-1}
    \]
    such that \eqref{eq:abcd} admits a unique solution 
    \begin{align*}
        (\zeta,\bfu) \in C([0,T_{\epsilon,\mu}];X_\mu^s(\R^{2}))
    \end{align*}
    satisfying the initial conditions $\zeta(0) = \zeta_0$ and $\bfu(0) = \bfu_0$. Moreover,
    \begin{align*}
        \sup_{t\in[0,T_{\epsilon,\mu}]} \norm{(\zeta,\bfu)(t)}_{X_\mu^s} \lesssim \norm{(\zeta_0,\bfu_0)}_{X_\mu^s}.
    \end{align*}
    Furthermore, the flow map depends continuously on the initial data.
\end{thm}

A first example of application of the previous theorems is the system 
 \begin{equation*}
    \left\lbrace
    \begin{array}{l}
    (1-b \mu \nabla \nabla \cdot) \zeta_t + \nabla \cdot {\bf u} + \epsilon {\bf u} \cdot \nabla \zeta + \frac{\epsilon}{2} \zeta \nabla \cdot {\bf u} = 0,\\
    (1-d \mu \nabla \nabla \cdot) {\bf u}_t + \nabla \zeta + \epsilon ({\bf u} \cdot \nabla) {\bf u} + \frac{\epsilon}{2} \zeta \nabla \cdot \zeta = 0,
    \end{array}\right.
    \end{equation*}
with $b,d>0$. In that case both $\psi'$ and $\psi''$ have a unique zero on $\R^{\ast}_{+}$. Since those zeros are different, we get from Theorem \ref{thm:wellposedness_sys2d_uniform_mu} an existence time of order $\epsilon^{-\frac43}$.

A second example of application of the previous theorems is the system 
 \begin{equation*}
    \left\lbrace
    \begin{array}{l}
    \zeta_t + \nabla \cdot {\bf u} + \epsilon {\bf u} \cdot \nabla \zeta + a \mu \Delta \nabla \cdot {\bf u} + \frac{\epsilon}{2} \zeta \nabla \cdot {\bf u} = 0,\\
    (1-d \mu \nabla \nabla \cdot) {\bf u}_t + \nabla \zeta + a \mu \Delta \nabla \zeta  + \epsilon ({\bf u} \cdot \nabla) {\bf u} + \frac{\epsilon}{2} \zeta \nabla \cdot \zeta = 0,
    \end{array}\right.
    \end{equation*}
with $a<0$, $b>0$, $d=0$ and $2a+b<0$. In that case $\psi'$ is nonvanishing but $\psi''$ has a unique zero on $\R^{\ast}_{+}$. We get from Theorem \ref{thm:wellposedness_sys2d_5/6} an existence time of order $\epsilon^{-1} (\mu^{\frac25}/\epsilon)^{\frac57}$.

\medskip

Finally we consider the following system
 \begin{equation*}
    \left\lbrace
    \begin{array}{l}
     \zeta_t + \nabla \cdot {\bf u} + \epsilon {\bf u} \cdot \nabla \zeta + \frac{\epsilon}{2} \zeta \nabla \cdot {\bf u} = 0,\\
    (1-d \mu \nabla \nabla \cdot) {\bf u}_t + \nabla \zeta + \epsilon ({\bf u} \cdot \nabla) {\bf u} + \frac{\epsilon}{2} \zeta \nabla \cdot \zeta = 0,
    \end{array}\right.
    \end{equation*}
    which corresponds to System \eqref{eq:abcd} with $a=b=0$ and $d>0$. Theorem \ref{thm:wellposedness_sys2d_uniform_mu} and Theorem \ref{thm:wellposedness_sys2d_1} provide an existence time $T$ of order
    \[
    T \sim \frac{1}{\epsilon} \max \left( \frac{1}{\epsilon^{\frac13}} ,  \frac{\sqrt{\mu}}{\epsilon \log \left( \frac{\sqrt{\mu}}{\epsilon^2} \right)} \right).
    \]
    In particular when $\epsilon = \mu$ note that $T \sim \epsilon^{-\frac32} ( \log( \epsilon^{-\frac32}) )^{-1}$. Furthermore, as noticed in Remark \ref{remark:classical_Boussinesq_change_unknowns}, one can get, after an appropriate change of unknowns, the so-called classical Boussinesq system (also called sometimes Amick-Schonbek system)
    
     \begin{equation}\label{eq:classical_Boussinesq}
    \left\lbrace
    \begin{array}{l}
     \zeta_t + \nabla \cdot {\bf u} + \nabla \cdot ((1+\epsilon \zeta) {\bf u}) = 0,\\
    (1-d \mu \nabla \nabla \cdot) {\bf u}_t + \nabla \zeta + \epsilon ({\bf u} \cdot \nabla) {\bf u} = 0
    \end{array}\right.
    \end{equation} 
    so that we can also obtain an improved existence time for System \eqref{eq:classical_Boussinesq}.
    
    \begin{thm}\label{thm:wellposedness_classical_Boussinesq_2d}
    Let $n=2$ and $d>0$. Let $\epsilon,\mu \in (0,1]$ and assume that $\epsilon \leq \frac12 \mu^{\frac12}$. Let $M>0$, $h_{\min}>0$ and $s \geq 6$. Assume that $(\zeta_0,\bfu_0) \in X^{s}_\mu(\R^2)$ with $\| (\zeta_{0},\bfu_{0}) \|_{X^{s}_{\mu}} \leq M$, that $\nabla^{\perp} \cdot \bfu_{0} = 0$ and that $1+\epsilon \zeta_{0} \geq h_{\min}$. Then there exists a constant $c>0$ that only depends on $M$ and $s$ and a positive time
    \[
         T_{\epsilon,\mu}= \frac{c}{\epsilon} \max \left( \frac{1}{\epsilon^{\frac13}} ,  \frac{\sqrt{\mu}}{\epsilon \log \left( \frac{\sqrt{\mu}}{\epsilon^2} \right)} \right)
    \]
    such that \eqref{eq:classical_Boussinesq} admits a unique solution 
    \begin{align*}
        (\zeta,\bfu) \in C([0,T_{\epsilon,\mu}];X_\mu^s(\R^{2}))
    \end{align*}
    satisfying the initial conditions $\zeta(0) = \zeta_0$ and $\bfu(0) = \bfu_0$. Moreover,
    \begin{align*}
        \sup_{t\in[0,T_{\epsilon,\mu}]} \norm{(\zeta,\bfu)(t)}_{X_\mu^s} \lesssim \norm{(\zeta_0,\bfu_0)}_{X_\mu^s} \text{   and  } \inf_{t\in[0,T_{\epsilon,\mu}]} (1+\epsilon \zeta(t,\cdot)) \geq \frac{h_{\min}}{2}.
    \end{align*}
\end{thm}

\subsection{Strategy and outline}\label{sec:strategy}
As in \cite{PSTT_2026} our strategy is to combine energy estimates with dispersive estimates. We explain here the strategy on the scalar case but it can be adapted to the system by considering an appropriate energy rather than the $H^{s}$-norm. Consider a solution $\zeta$ on $[0,T]$ of 
\[
    \partial_t \zeta +\frac{1}{\sqrt{\mu}} \varphi(\sqrt{\mu} D) \partial_x \zeta + \epsilon \zeta \partial_x \zeta =0.
\]
Using Kato-Ponce commutator estimate \eqref{eq:kato_ponce} one can prove that for $s>\tfrac{d}{2}+1$
\begin{align} \label{en:est}
    \frac{\d}{\d t} \Big( \norm{\zeta(t)}_{H^s_x}^2\Big) &\le c_{s}  \epsilon \norm{\partial_x \zeta(t)}_{L^\infty_x} \norm{\zeta(t)}_{H^s_x}^2
\end{align}
so that from Gr\"{o}nwall's inequality, we have 
\begin{align}\label{eq:est_eta_v_sec_1}
    \norm{\zeta}_{L^\infty_T H^s_x} \le \mathrm{e}^{c_{s} \epsilon  \norm{\partial_x \zeta}_{L^1_T L^\infty_x} } \norm{\zeta_0}_{H^s_x}.
\end{align}
Then to enhance the lifespan we use Strichartz estimates on Duhamel's formulation
\[
\zeta(t,\cdot) = e^{- t \frac{1}{\sqrt{\mu}} \varphi(\sqrt{\mu} D) \partial_x} \zeta_{0} + \frac{\epsilon}{2} \int_{0}^{t} e^{ (s- t) \frac{1}{\sqrt{\mu}} \varphi(\sqrt{\mu} D) \partial_x} \partial_{x} (\zeta^{2}(t,\cdot)) dt
\]
The first term is controlled through a standard Strichartz estimate whereas we use a dual Strichartz estimate for the second term. In case of a favorable dispersion, typically when $\psi''$ does not vanish on $\R_{+}^{\ast}$ and $\psi'''(0) \neq 0$ (where we recall that $\psi$ is defined through $\psi(\xi) = \varphi(\xi)\xi$) we obtain that
\[
    \epsilon \norm{\partial_x \zeta}_{L^1_T L^\infty_x} \lesssim \epsilon \mu^{-\frac{1}{4} }   T^{\frac{3}{4}}  \norm{\zeta}_{L^\infty_TH^{s_{0}}_x} +  \epsilon^2  \mu^{-\frac{1}{2}}  T^{\frac{3}{2}} \norm{\zeta}^2_{L^\infty_TH^{s_{0}}_x}
\]
for some $s_{0}$ large enough (that only depends on the dispersion) so that we can extend the existence time up to a timescale of order $\frac{1}{\epsilon} \left( \frac{\mu}{\epsilon} \right)^{\frac13}$.

\medskip
\indent The paper is organized as follows. Technical estimates are provided in Subsection \ref{sec:tech_est}. In Section \ref{sec:vanish_derivative_abcd_phase}  we gather different results concerning the phase \eqref{abcd_phase}. Section \ref{sec:strichartz_estimate} is devoted to Strichartz estimates for the semigroup associated to \eqref{eq:gen_whit} and \eqref{eq:abcd}, taking care of the dependence of the parameter $\mu$. Theorem \ref{thm:main_w} is proved in Section \ref{sec:gen_disp_eq}, Theorem \ref{thm:wellposedness_sys1dabcd} in Section \ref{sec:bous1d} and Theorem \ref{thm:wellposedness_sys2d_uniform_mu}, Theorem \ref{thm:wellposedness_sys2d_5/6} and Theorem \ref{thm:wellposedness_sys2d_1} in Section \ref{sec:bous2d}. Section \ref{sec:proof_2d_classical_Boussinesq} is devoted to the proof of Theorem \ref{thm:wellposedness_classical_Boussinesq_2d}. In Section \ref{sec:derivationFSabcd} we provide a derivation of System \eqref{eq:abcd} and then prove a local wellposedness result. Finally Section \ref{sec:disp_estim} gathers different dispersive estimates that are useful in this paper.

\subsection{Notation}

\begin{itemize}
 \item We let $C$ denote a positive constant which may change from line to line. 
\item We use the standard notations $\sim$, $\lesssim$, and $\gtrsim$ involving implicit constants that are independent of $\mu$, $\epsilon$, and the time $T$.
\item We denote by $[A,B] = AB -BA$ the commutator between two operators $A$ and $B$. 
\item Let $L^p(\R^n)$ denote the Lebesgue $p$-integrable functions on $\R^n$ equipped with the norm $\norm{v}_{L^p_x} = (\int_{\R^n} |v|^p \d x)^{1/p}$ for all $p\in [1,\infty)$ and the usual modification for $p=\infty$. Additionally, for any $f,g \in L^2(\R^n)$, we denote the scalar product by $\scalarprod{f}{g}_{L^2_x} = \int_{\R^n} f(x) \overline{g(x)} \d x$.
 \item For simplicity in notation, we denote $L^p_T X:= L^p((0,T);X)$ for any Banach space $X$ (of functions on $\R^n$), $T>0$, and $p \in [1,\infty]$. For $p\in [1,\infty)$,  $L^p_T X$ is equipped with the norm $\norm{f}_{L^p_T X_x} = \Big( \int_0^T \norm{f(\cdot,t)}_{X_x}^p \d t \Big)^{1/p}$ and with the usual modifications for $p=\infty$. The subscript on $X$ is included to make a clear distinction between the norms in time and space. 
\item Let $\mathcal{S}(\R^n)$ denote the Schwartz space.
\item For any $u \in \mathcal{S}(\R^n)$, let $\mathcal{F} u =  \widehat{u} = (u)^{\wedge} $ and $\mathcal{F}^{-1} u = \widecheck{u} =  (u)^{\vee}$ denote the Fourier transform and the inverse Fourier transform, respectively. 
  \item Let $m:\R\rightarrow \R$ be a smooth function, then we denote by $m(D)$ the Fourier multiplier defined by the Fourier transform as $\widehat{m(D)f}(\xi) =m(\xi) \widehat{f}(\xi)$.
\item We denote by $\mathbf{R} = (R_1,R_2)$ the Riesz transforms, where $R_j$ is defined via the Fourier transform as $R_jf = ( -i\frac{\xi_j}{|\xi|} \widehat{f} )^\vee$ for  $j=1,2$ and $f \in \mathcal{S}(\R^2)$.
\item We let $D=-i \partial_x$ for $n=1$ and $D=-i \nabla$ for $n=2$. 
\item For any $s\in \R$ and $\xi \in \R^n$,  the multiplier $\widehat{|D|^sf}(\xi) = |\xi|^s \widehat{f}(\xi)$ is referred to as the Riesz potential of order $-s$. If $n=s=1$, we may write $|D| = \mathcal{H}\partial_x$, where $\mathcal{H}$ is the Hilbert transform defined by the Fourier transform as $\widehat{\mathcal{H}f}(\xi) = -i \mathrm{sgn}(\xi) \widehat{f}(\xi)$. Similarly, for $n=2$ and $s=1$, we may write $|D| = \mathbf{R} \cdot \nabla$.
\item We use the Japanese bracket $\jbrack{\xi}:= (1+|\xi|^2)^{1/2}$ for $\xi \in \R^n$.
\item For any $s\in \R$, $J^s = \jbrack{D}^s$ denotes the Bessel potential of order $-s$. 
\item The Sobolev space $H^{s}(\R^n)$ has the norm
 $\norm{f}_{H^{s}} = \norm{J^s f }_{L^2}$. 
 \item Let $\chi \in C^\infty_c((-2,2))$ such that $\chi(s) = 1$ on $|s| \leq 1$. We define $P(s) := \chi (s) - \chi(2s)$.
\end{itemize}


\subsection{Technical estimates}\label{sec:tech_est}

To deduce energy estimates we recall the following Kato-Ponce commutator estimates and Moser's tame estimates.
\begin{prop}[Kato-Ponce commutator estimates \cite{Kato1988}, Moser's tame estimates \cite{Moser1966}]
    Let $n \in \N^{\ast}$. Let $s \geq 0$, $f\in H^s(\R^n)$, and $g\in H^{s-1}(\R^n)$. Then
    \begin{align}\label{eq:kato_ponce}
        \norm{[J^s,f] g}_{L^2_x} \lesssim \norm{\nabla f}_{L^\infty_x} \norm{J^{s-1} g}_{L^2_x} + \norm{J^s f}_{L^2_x} \norm{ g}_{L^\infty_x}
    \end{align}
    Let $s \geq 0$, $f,g \in H^s(\R^n) \cap L^{\infty}(\R^{n})$. Then
    \begin{align}\label{eq:moser_tame}
        \norm{f g}_{H^{s}} \lesssim \norm{f}_{L^{\infty}} \norm{g}_{H^{s}}  + \norm{f}_{H^{s}} \norm{ g}_{L^{\infty}}.
    \end{align}
\end{prop}

We also provide a fractional Leibniz rule for $J^{s}$ in $L^{1}(\R^{n})$. A proof of such a result can for instance be found in  \cite{Grafakos2012,Grafakos2014}.

\begin{prop}[Fractional Leibniz rule]\label{prop:leibniz_J}
    Let $n \in \N^{\ast}$. Let $s \geq 0$ and $f,g\in H^{s}(\R^n)$. Then
    \begin{align}\label{eq:liebniz_rule}
        \norm{J^{s} (f g)}_{L^{1}} \lesssim \norm{f}_{H^{s}} \norm{ g}_{H^{s}}.
    \end{align}
\end{prop}

Finally we provide useful estimates. A proof of the following results can for instance be found in \cite[Appendix B]{Melinand2024_wiley} based on \cite[V.3.1,V.3.2]{Stein1970}.

\begin{lem}\label{lem:besselprop}
Let $n \in \N^{\ast}$. Let $b>0$. There exists a constant $C>0$ such that for any $a \geq 0$ and any $f \in L^{1}(\R^n)$
\[
\left\| (1+ a |D|^2)^{-\frac{1}{2}} f \right\|_{L^{1}} \leq C \| f \|_{L^{1}}  \text{  ,   } \left\| \sqrt{\frac{1 + ba |D|^2}{1 + a |D|^2}} f \right\|_{L^{1}} \leq C \| f \|_{L^{1}}.
\]
We also have for any $f \in L^{1}(\R^n)$ and any $s > \tilde s \geq 0$ that 
\[
\left\| J^{-s} |D|^{s} f \right\|_{L^{1}} \lesssim \| f \|_{L^{1}} \text{   and   } \left\| J^{\tilde s} f \right\|_{L^{1}} \lesssim \| J^{s} f \|_{L^{1}}.
\]
\end{lem}

\begin{lem}\label{lem:Rieszhighfreq}
Let $n \in \N^{\ast}$, $\alpha \geq 0$ and $p \in [1,\infty]$. Let $\chi$ a smooth compactly supported function that is equal to $1$ near $0$. There exists a constant $C>0$ such that 
\[
\left\| \frac{1- \chi(\sqrt{\mu} |D|)}{\left( \sqrt{\mu} |D| \right)^{\alpha}} f \right\|_{L^{p}} \leq C \| f \|_{L^{p}}.
\]
\end{lem}

\section{Zeros of derivatives of the phase $\eqref{abcd_phase}$}\label{sec:vanish_derivative_abcd_phase} 

We recall the phase for abcd system:
\begin{equation*}
\psi(y) = y \frac{1-ay^2}{\sqrt{(1+by^2)(1+dy^2)}}.
\end{equation*}
Our first goal is to find when $\psi''$ is non vanishing and, if not, if the corresponding zero has a multiplicity.

\begin{lem}\label{deriv2_phaseabcd}
Let $a,b,d \in \R$ be such that $a \leq 0$ and $b,d \geq 0$. Assume that $(b,d) \neq (-a,-a)$. Then $\psi''$ has a zero on $\R^{\ast}_{+}$ if and only if $bd=0$ and $a(2a+b+d)<0$ or if $bd \neq 0$. Furthermore if $r>0$ is a zero of $\psi''$ then $\psi'''(r) \neq 0$.
\end{lem}

\begin{remark}
As the proof reveals we have $\psi'' \equiv 0$ if and only if $(ab+ad+2bd,2a+b+d) = (0,0)$. Note also that
\small
\[
\psi''(y) = y \frac{bd(ab+ad+2bd)y^{6}+(-2(b+d)(ab+ad+2bd)+3bd(2a+b+d))y^{4}-5(ab+ad+2bd)y^{2}-3(2a+b+d)}{(1+by^2)^{\frac52}(1+dy^2)^{\frac52}}
\]
\normalsize
hence the different values of $\alpha$ provided in Table \ref{table_value_alplha_psi_abcd}.
\end{remark}

\begin{proof}
We note that for any $y \in \R$
\[
\psi''(y) = \frac{yR(y^2)}{(1+by^2)^{\frac52}(1+dy^2)^{\frac52}}
\]
where
\[
R(z) = bd(ab+ad+2bd)z^{3}+(-2(b+d)(ab+ad+2bd)+3bd(2a+b+d))z^{2}-5(ab+ad+2bd)z-3(2a+b+d).
\]
Let $y \in \R^{\ast}$. Then $\psi''(y)=0$ if and only if $R(y^2)=0$ whereas $\psi'''(y)=0$ if and only if $R'(y^2)=0$. In particular $\psi''$ and $\psi'''$ have a common nonzero root if and only if $R$ and $R'$ have a common positive root. It is then convenient to introduce the two quantities
\[
S := ab+ad+2bd \text{   and   } T := 2a+b+d.
\]
Note that we can not have $(S,T)=(0,0)$.

Assume first that $bd=0$. In that case
\[
R(z) = -2(b+d)Sz^{2}-5Sz-3T.
\]
If $S=0$, then $T \neq 0$ and $R$ is constant and non zero. If $S<0$, then $R'(z)=-4(b+d)Sz-5S>0$ on $\R^{\ast}_{+}$ so that $R$ has a positive zero if and only if $-3(2a+b+d)=-3T=R(0) < 0$.

Assume now that $bd \neq 0$. We notice that
\[
R(\tfrac{1}{\sqrt{bd}}) = - 2S \left( \tfrac{2}{\sqrt{bd}} + \tfrac{b+d}{bd} \right)
\]
and if $S \neq 0$, that $R(z) \underset{+\infty}{\sim} bdSz^{3}$. That proves that $R$ has a positive zero. Denote by $r_{0}$ such a root.

If $S=0$ and $T \neq 0$ 
\[
R(z) = 3T(bdz^2-1)
\]
whereas if $T=0$ and $S \neq 0$ then
\[
R(z) = S z (bdz^2-2(b+d)z-5).
\]
In both cases $R'(r_{0}) \neq 0$. Finally, in the case $S \neq 0$ and $T \neq 0$ note that
\begin{align*}
&R(r_{0})=0 \iff (bdr_{0}^3-2(b+d)r_{0}^2-5r_{0})S = 3(1-bdr_{0}^2)T,\\
&R'(r_{0})=0 \iff (3bdr_{0}^2-4(b+d)r_{0}-5)S = -6bdr_{0}T.
\end{align*}
Therefore if $R'(r_{0})=0$ we must have
\[
b^2d^2r_{0}^4+2dbr_{0}^2+4(b+d)r_{0}+5=0
\]
which is not possible since $r_{0},b,d > 0$.
\end{proof}

Then we study when $\psi'$ has a zero on $\R$.

\begin{lem}\label{deriv1_phaseabcd}
Let $a,b,d \in \R$ be such that $a \leq 0$ and $b,d \geq 0$. Assume that $(b,d) \neq (-a,-a)$. Then $\psi'$ has a zero on $\R^{\ast}_{+}$ if and only if $bd \neq 0$, $a \in ( \frac{-bd}{2b+2d},0]$ and
\[
9a^4(b^2 - bd + d^2) + 2a^3(b+d)(4b^2 - bd + 4d^2) + 6a^2bd(2b^2 + bd + 2d^2) + 6a(b+d)b^2d^2 + b^3d^3 \geq 0.
\]
Furthermore, when $r>0$ is a zero of $\psi'$, $\psi''(r) = 0$ if and only if $bd \neq 0$, $a \in (\frac{-bd}{2b+2d},0)$ and 
\[
9a^4(b^2 - bd + d^2) + 2a^3(b+d)(4b^2 - bd + 4d^2) + 6a^2bd(2b^2 + bd + 2d^2) + 6a(b+d)b^2d^2 + b^3d^3 = 0.
\]
Finally in the case $bd \neq 0$ there exists a unique $a_{0} \in (\frac{-bd}{2b+2d},0)$ such that 
\[
9a_{0}^4(b^2 - bd + d^2) + 2a_{0}^3(b+d)(4b^2 - bd + 4d^2) + 6a_{0}^2bd(2b^2 + bd + 2d^2) + 6a_{0}(b+d)b^2d^2 + b^3d^3 = 0
\]
so that $\psi'$ has a zero on $\R^{\ast}_{+}$ if and only if $a \in [a_{0},0)$ and $\psi'$ and $\psi''$ have a common zero if and only if $bd \neq 0$ and $a=a_{0}$.
\end{lem}

\begin{remark}
As the proof reveals we have

\[
\psi'(y) = \frac{-abd y^6 - (2ab+2ad+bd) y^4 -3ay^2+1}{(1+by^2)^{\frac32}(1+dy^2)^{\frac32}}
\]
hence the different values of $l$ provided in Table \ref{table_value_alplha_psi_abcd}.

\end{remark}

\begin{proof}
We note that for any $y \in \R$
\[
\psi'(y) = \frac{P(y^2)}{(1+by^2)^{\frac32}(1+dy^2)^{\frac32}}
\]
where
\[
P(z) = -abd z^3 - (2ab+2ad+bd) z^2 -3az+1.
\]
When $2ab+2ad+bd \leq 0$, $P$ in nonvanishing on $\R^{\ast}_{+}$. On the other hand when $bd \neq 0$ and $a=0$, $P$ has a unique positive root $r_{0}$ and $P'(r_{0}) \neq 0$. We now focus on the case $abd \neq 0$ and $2ab+2ad+bd > 0$. We note that $P$ has a negative root on $\R^{\ast}_{-}$ and that $P'>0$ on $\R^{\ast}_{-}$. The discriminant of $P$ is then
\[
\Delta = 9a^4(b^2 - bd + d^2) + 2a^3(b+d)(4b^2 - bd + 4d^2) + 6a^2bd(2b^2 + bd + 2d^2) + 6a(b+d)b^2d^2 + b^3d^3.
\]
and the two first points follow. We finally prove the last point. Define for simplicity 
\[
Q(a):=9a^4(b^2 - bd + d^2) + 2a^3(b+d)(4b^2 - bd + 4d^2) + 6a^2bd(2b^2 + bd + 2d^2) + 6a(b+d)b^2d^2 + b^3d^3.
\]
We note that
\[
Q \left( - \frac{bd}{2b+2d} \right) = - \frac{27 b^{4} d^{4} (b^{2}+3bd+d^{2})}{16 (b+d)^{4}}<0 \text{   and   } Q(0) = b^{3} d^{3} >0.
\]
Furthermore
\[
Q'(a) = 36a^3(b^2 - bd + d^2) + 6a^2(b+d)(4b^2 - bd + 4d^2) + 12abd(2b^2 + bd + 2d^2) + 6(b+d)b^2d^2
\]
and
\[
Q''(a) = 108a^2(b^2 - bd + d^2) + 12a(b+d)(4b^2 - bd + 4d^2) + 12bd(2b^2 + bd + 2d^2)
\]
so that when $a \geq -\tfrac{bd}{2(b+d)}$ we have $Q''(a) \geq 108a^2(b^2 - bd + d^2) + 18 b^{2} d^{2}> 0$. Since
\[
Q' \left( -\frac{bd}{2(b+d)} \right) = \frac{27 b^{4} d^{4}}{2 (b+d)^3} >0
\]
we have $Q'(a)>0$ when $a \geq -\tfrac{bd}{2(b+d)}$ and the result follows. 
\end{proof}

\section{Strichartz estimates}\label{sec:strichartz_estimate}

\subsection{Strichartz estimates for the general dispersive scalar equation \eqref{eq:gen_whit}}

We recall Assumptions \eqref{psi_assumpt} satisfied by $\psi$:
\begin{equation*}
\begin{aligned}
&\psi \in \mathcal{C}^{p}(\R^{\ast}) \text{ for some } p \geq 2 \text{  ,  } \psi \text{  is odd  ,  } \displaystyle \sum_{k=2}^{p} |\psi^{(k)}| > 0 \text{  on } \R^{\ast}_{+},\\
&|\psi''(\xi)| \gtrsim |\xi|^{\alpha} \text{  when  } |\xi| \gg 1 \text{  for some  } \alpha \in \R \text{  with  } \alpha \notin \{-2,-1\},\\
&\text{if } p=2 \text{ we also have } |\psi'(\xi) - l | \sim |\xi|^{\alpha+1} \text{  when  } |\xi| \gg 1 \text{  for some  } l \in \R,\\
&|\psi''(\xi)| \sim |\xi|^{\beta} \text{  when  } |\xi| \ll 1 \text{  for some  } \beta \leq 4 \text{  with  } \beta \notin \{-2,-1\},\\
&\text{if } p=2 \text{ we also have } |\psi'(\xi) - k | \sim |\xi|^{\beta+1} \text{  when  } |\xi| \ll 1 \text{  for some  } k \in \R,\\
\end{aligned}
\end{equation*}
We derive Strichartz estimates for the unitary group $\left( \mathrm{e}^{-\frac{it}{\sqrt{\mu}} \psi(\sqrt{\mu} D)} \right)_{t \in \R}$.

\begin{prop}\label{strichartz1d}
Let $\psi$ satisfying \eqref{psi_assumpt}. Define $\sigma = \max \left( \frac{p-2-\alpha}{p},\frac{p-2-\beta}{p},0 \right)$. There exists a constant $C>0$ such that for any $\mu \in (0,1]$ and any $T>0$
\begin{align*}
&\left\| \mathrm{e}^{-\frac{it}{\sqrt{\mu}} \psi(\sqrt{\mu} D)} \partial_{x} f \right\|_{L^{2p}_{t}([0,T];L^{\infty}_{x})} \leq C \mu^{-\frac{\beta+1}{2} \frac{1}{2p}} \| f \|_{H^{\frac{\sigma}{2}+1}},\\
&\left\| \int_{0}^{t} \mathrm{e}^{\frac{i(s-t)}{\sqrt{\mu}} \psi(\sqrt{\mu} D)} \partial_{x}^{2} F(s,\cdot) ds \right\|_{L^{2p}_{t}([0,T];L^{\infty}_{x})} \hspace{-0.5cm} \leq C \mu^{-\frac{\beta+1}{2} \frac1p}  \| J^{\sigma +2} F \|_{L^{\frac{2p}{2p-1}}_{t} \left( [0,T];L^{1}_{x} \right)}.
\end{align*}
\end{prop}

\begin{proof}
Our first goal is to obtain dispersive estimates. Let $\chi$ be a smooth compactly supported function whose support is small enough and that is equal to $1$ near $0$. Let $\tilde \chi$ be a smooth compactly supported function that is equal to $1$ near $0$ on a large enough ball. Let $g \in S(\R)$.

We begin with the low frequencies. We use Lemma \ref{lem:disp1dlowfreq} (with $s=\frac{\beta+2-p}{p}$) and get
\[
\left\| \mathrm{e}^{-\frac{it}{\sqrt{\mu}} \psi(\sqrt{\mu} D)} \tilde \chi(\sqrt{\mu} |D|) \chi(\sqrt{\mu} |D|) |D|^{\frac{\beta+2-p}{p}} g \right\|_{L^{\infty}} \lesssim \frac{\mu^{-\tfrac{1+\beta}{2p}}}{|t|^{\frac1p}} \| g \|_{L^{1}}.
\]
Then we take care of the intermediate frequencies. We use Lemma \ref{lem:disp1dintermedfreq} (with $s=\frac{\beta+2-p}{p}$) and obtain that 
\[
\left\| \mathrm{e}^{-\frac{it}{\sqrt{\mu}} \psi(\sqrt{\mu} D)} \tilde \chi(\sqrt{\mu} |D|) (1- \chi(\sqrt{\mu} |D|)) |D|^{\frac{\beta+2-p}{p}} g \right\|_{L^{\infty}} \lesssim \frac{\mu^{-\tfrac{1+\beta}{2p}}}{|t|^{\frac1p}} \| g \|_{L^{1}}.
\]
Finally we study the high frequencies. We consider first the case $\alpha+2-p \leq 0$. We get from Lemma \ref{lem:disp1dhighfreq} (with $s=\frac{\alpha+2-p}{p}$) that 
\begin{equation}\label{eq:bound_1d_1}
\left\| \mathrm{e}^{-\frac{it}{\sqrt{\mu}} \psi(\sqrt{\mu} D)} (1-\tilde \chi(\sqrt{\mu} |D|))  |D|^{\frac{\alpha+2-p}{p}} g \right\|_{L^{\infty}} \lesssim \frac{\mu^{-\tfrac{1+\alpha}{2p}}}{|t|^{\frac1p}} \| g \|_{L^{1}}.
\end{equation}
If $\beta \geq \alpha$ then 
\[
\left\| \mathrm{e}^{-\frac{it}{\sqrt{\mu}} \psi(\sqrt{\mu} D)} (1-\tilde \chi(\sqrt{\mu} |D|))  |D|^{\frac{\alpha+2-p}{p}} g \right\|_{L^{\infty}} \lesssim \frac{\mu^{-\tfrac{1+\beta}{2p}}}{|t|^{\frac1p}} \| g \|_{L^{1}}.
\]
whereas if $\beta \leq \alpha$  using Lemma \ref{lem:Rieszhighfreq} and the bound \eqref{eq:bound_1d_1} we get
\begin{align*}
\left\| \mathrm{e}^{-\frac{it}{\sqrt{\mu}} \psi(\sqrt{\mu} D)} (1-\tilde \chi(\sqrt{\mu} |D|))  |D|^{\frac{\beta+2-p}{p}} g \right\|_{L^{\infty}} &= \mu^{\frac{\alpha-\beta}{2p}} \left\| \mathrm{e}^{-\frac{it}{\sqrt{\mu}} \psi(\sqrt{\mu} D)} (1-\tilde \chi(\sqrt{\mu} |D|)) \left( \sqrt{\mu} |D| \right)^{\frac{\beta-\alpha}{p}} |D|^{\frac{\alpha+2-p}{p}} g \right\|_{L^{\infty}}\\
&\lesssim \frac{\mu^{-\tfrac{1+\beta}{2p}}}{|t|^{\frac1p}} \| g \|_{L^{1}}.
\end{align*}

Then we consider the case $\alpha+2-p > 0$.  We use Lemma \ref{lem:disp1dhighfreq}-(1) (with $s=0$) and then sum for all $k \in \mathbb{Z}$ such that $2^{k} \gtrsim 1$ so that
\[
\left\| \mathrm{e}^{-\frac{it}{\sqrt{\mu}} \psi(\sqrt{\mu} D)} (1- \tilde \chi(\sqrt{\mu} |D|))  g \right\|_{L^{\infty}} \lesssim \frac{\mu^{-\tfrac{p-1}{2p}}}{|t|^{\frac1p}} \| g \|_{L^{1}}.
\]
Splitting the cases $\beta +1 \leq p-1$ and $\beta+1 \geq p-1$ we obtain
\[
\left\| \mathrm{e}^{-\frac{it}{\sqrt{\mu}} \psi(\sqrt{\mu} D)} (1- \tilde \chi(\sqrt{\mu} |D|)) |D|^{\max(\tfrac{p-2-\beta}{p},0)} g \right\|_{L^{\infty}} \lesssim \frac{\mu^{-\tfrac{\beta+1}{2p}}}{|t|^{\frac1p}} \| g \|_{L^{1}}.
\]

Using the previous bounds (note that in our setting $\frac{\beta+2-p}{p} \leq 2$) together with Lemma \ref{lem:besselprop} we obtain the global dispersive estimate
\[
\left\| \mathrm{e}^{-\frac{it}{\sqrt{\mu}} \psi(\sqrt{\mu} D)} \partial_{x}^{2}  g \right\|_{L^{\infty}} \lesssim \frac{1}{|t|^{\frac1p}} \mu^{-\frac{\theta}{p}} \| J^{\sigma+2}  g \|_{L^{1}}.
\]
The Strichartz estimates follow from a $T^{\ast} T$ argument with $T$ defined as
\[
T : F \in L^{\frac{2p}{2p-1}}_{t} \left( [0,T];L^{1}(\R) \right) \mapsto \int_{\R} \mathrm{e}^{-\frac{is}{\sqrt{\mu}} \psi(\sqrt{\mu} D)} J^{-\frac{\sigma}{2}-1} \partial_{x} F(s,\cdot) ds \in L^{2}(\R).
\]
\end{proof}

We now obtain a bound (that depends on the dispersion) on $\norm{\partial_x \zeta}_{L^1_TL^\infty_x}$. We introduce a general linear inhomogeneous dispersive initial value problem of the form
\begin{align}\label{eq:inhom_lin_sys_1d}
    \begin{dcases}
         \partial_t u + \frac{i}{\sqrt{\mu}} \psi(\sqrt{\mu} D)  u= \epsilon \partial_{x} F,\\
         u(x,0) = u_{0}(x).
    \end{dcases}
\end{align}

\begin{cor}\label{cor:boundedness_gen_whitham}
Let $\psi$ satisfying \eqref{psi_assumpt}. Let $s \geq  \max \left( \frac{p-2-\alpha}{p},\frac{p-2-\beta}{p},0 \right) + 2$, $\epsilon,\mu \in (0,1]$ and $T>0$. Assume that $J^{s} F \in C([0,T];L^{1}_{x}(\R))$ and let $\zeta \in C([0,T];H^{s}_{x}(\R))$ be a solution of \eqref{eq:inhom_lin_sys_1d}. Then there exists a constant $C>0$ independent of $\mu$, $\epsilon$, $\zeta$ and $F$ such that
\[
\epsilon \norm{\partial_x \zeta}_{L^1_TL^\infty_x} \leq C  \left( \epsilon \left( \frac{\epsilon}{\mu^{\frac{\beta+1}{2}}} \right)^{\frac{1}{2p-1}} T \right)^{\frac{2p-1}{2p}}  \norm{\zeta_0}_{H^{\frac{s}{2}}} + C \left( \epsilon \left( \frac{\epsilon}{\mu^{\frac{\beta+1}{2}}} \right)^{\frac{1}{2p-1}} T \right)^{\frac{2p-1}{p}} \norm{J^{s} F}_{L^\infty_T L^{1}_x}.
\]
\end{cor}
\begin{proof}
    By Duhamel's principle we note that
    \[
    \zeta(t,\cdot) = \mathrm{e}^{-\frac{it}{\sqrt{\mu}} \psi(\sqrt{\mu} D)} \zeta_{0} + \epsilon \int_{0}^{t} \mathrm{e}^{\frac{i(s-t)}{\sqrt{\mu}} \psi(\sqrt{\mu} D)} \partial_{x}^{2} F(s,\cdot) ds.
    \]
    Then using H\"older's inequality we note that
    \[
    \epsilon \norm{\partial_x \zeta}_{L^1_TL^\infty_x} \leq \epsilon T^{\frac{2p-1}{2p}} \norm{\partial_x \zeta}_{L^{2p}_TL^\infty_x}
    \]
    so that thanks to Proposition \ref{strichartz1d} we obtain
    \[
    \epsilon \norm{\partial_x \zeta}_{L^1_TL^\infty_x} \lesssim \epsilon T^{\frac{2p-1}{2p}} \mu^{-\frac{\beta+1}{2}\frac{1}{2p}} \| \zeta_{0} \|_{H^{\frac{s}{2}}} + \epsilon T^{\frac{2p-1}{2p}} \epsilon \mu^{-\frac{\beta+1}{2}\frac1p} \| J^{s} F \|_{L^{\frac{2p}{2p-1}}_T L^{1}_x}.
    \]
    The desired estimate follows.
\end{proof}

\subsection{Strichartz estimates for System \eqref{eq:abcd} when $n=1$}

We recall the phase $\psi$ for System \eqref{eq:abcd}
\[
\psi(y) = y \frac{1-ay^2}{\sqrt{(1+by^2)(1+dy^2)}}.
\]
Note that actually $\psi$ satisfies \eqref{psi_assumpt} with $k=1$, $\beta=1$ when $2a+b+d \neq 0$ and $\beta=3$ when $2a+b+d = 0$ and $(\alpha,l)$ is a described in Table  \ref{table_value_alplha_psi_abcd}.

\begin{prop}\label{strichartzsystem1d}
Let $n=1$ and $a,b,d \in \R^{3}$ be such that $a \leq 0$, $b,d \geq 0$ and $(b,d) \neq (-a,-a)$. Define $\psi$ through \eqref{abcd_phase} and $\alpha$ through Table \ref{table_value_alplha_psi_abcd}. Let $\beta=1$ if $2a +b +d \neq 0$ and $\beta=3$ else. Define $p$ as:
    \begin{itemize}
    \item $p=3$ if $bd=0$ and $a(2a+b+d)<0$ or if $bd \neq 0$,
    \item $p = \tfrac52$ when $(bd,2a+b+d) = (0,0)$,
    \item $p=2$ else.
    \end{itemize}
    There exists a constant $C>0$ such that for any $\mu \in (0,1]$ and any $T>0$
\begin{align*}
&\left\| \mathrm{e}^{\pm \frac{it}{\sqrt{\mu}} \psi(\sqrt{\mu} D)} \partial_{x} f \right\|_{L^{2p}_{t}([0,T];L^{\infty}_{x})} \leq C \mu^{-\frac{1+\beta}{4p}} \| f \|_{H^{\max \left( \frac{p-2-\alpha}{2p} , 0 \right)+1}},\\
&\left\| \int_{0}^{t} \mathrm{e}^{\pm\frac{i(s-t)}{\sqrt{\mu}} \psi(\sqrt{\mu} D)} \partial_{x} F(s,\cdot) ds \right\|_{L^{2p}_{t}([0,T];L^{\infty}_{x})} \hspace{-0.5cm} \leq C \mu^{-\frac{1+\beta}{2p}} \| J^{\max \left( \frac{p-2-\alpha}{p} , 0 \right) +1} F \|_{L^{\frac{2p}{2p-1}}_{t} \left( [0,T];L^{1}_{x} \right)}.
\end{align*}
\end{prop}

\begin{proof}
The proof of dispersive estimates follow similarly as in the proof of Proposition \ref{strichartz1d} together with Lemma \ref{deriv2_phaseabcd}. Only the case $p=\tfrac52$ has to be explained. In that case we have $bd \neq 0$, $a = -\frac{b+d}{2}<0$, $(\alpha,\beta)=(0,3)$ and $\psi''>0$ on $\R^{\ast}_{+}$. Let $\chi$ be a smooth compactly supported function that is equal to $1$ near $0$. Let $f \in S(\R)$. For low frequencies we use Lemma \ref{lem:disp1dlowfreq}-(2) (with $s=1$) and get
\[
\left\| \mathrm{e}^{\pm\frac{it}{\sqrt{\mu}} \psi(\sqrt{\mu} D)} \chi(\sqrt{\mu} |D|) \partial_{x} g \right\|_{L^{\infty}} + \left\| \mathrm{e}^{\pm\frac{it}{\sqrt{\mu}} \psi(\sqrt{\mu} D)} \chi(\sqrt{\mu} |D|)  |D| g \right\|_{L^{\infty}} \lesssim \frac{\mu^{-\tfrac45}}{|t|^{\frac25}} \| g \|_{L^{1}},
\]
Then for the high frequencies we get from Lemma \ref{lem:disp1dhighfreq}-(2) (with $s=-\frac15$) that 
\[
\left\| \mathrm{e}^{\pm\frac{it}{\sqrt{\mu}} \psi(\sqrt{\mu} D)} (1 - \chi(\sqrt{\mu} |D|))  |D|^{-\frac15} g \right\|_{L^{\infty}} \lesssim \frac{\mu^{-\frac15}}{|t|^{\frac25}} \| g \|_{L^{1}}.
\]
This provides a dispersive estimate in that case. 

We then obtain in the general case that for any $m \in \{0,1\}$
\[
\left\| \mathrm{e}^{\pm \frac{it}{\sqrt{\mu}} \psi(\sqrt{\mu} D)} J^{-\max \left( \frac{p-2-\alpha}{p},0 \right)-1} \partial_{x} \mathcal{H}^{m}  g \right\|_{L^{\infty}} \lesssim \frac{1}{|t|^{\frac1p}} \mu^{-\frac{1+\beta}{2p}} \| g \|_{L^{1}}.
\]
and the result follows from a $T^{\ast} T$ argument.
\end{proof}

We can now obtain a bound on $\norm{\partial_x \zeta}_{L^1_TL^\infty_x}$. We introduce a general linear inhomogeneous dispersive initial value problem of the form

\begin{align}\label{eq:inhom_lin_sys_1d_2}
    \begin{dcases}
         \partial_t u \pm \frac{i}{\sqrt{\mu}} \psi(\sqrt{\mu} D)  u = \epsilon G,\\
         u(x,0) = u_{0}(x).
    \end{dcases}
\end{align}
One can similarly prove as in Corollary \ref{cor:boundedness_gen_whitham} the following result.

\begin{cor}\label{cor:boundedness_gen_abcd1d}
Assume that we are under the assumption of Proposition \ref{strichartzsystem1d}. Define $\theta = 1$ if $2a + b + d \neq 0$ and $\theta = 2$ else. Let $s \geq \max \left( \frac{p-2-\alpha}{p} , 0 \right) + 1$, $\epsilon,\mu \in (0,1]$ and $T>0$. Assume that $J^{s} G \in C([0,T];L^{1}_{x}(\R))$ and let $u \in C([0,T];H^{s}_{x}(\R))$ be a solution to \eqref{eq:inhom_lin_sys_1d_2}. Then there exists a constant $C>0$ independent of $\mu$, $\epsilon$, $\zeta$ and $G$ such that
\[
      \epsilon \norm{\partial_x u}_{L^1_TL^\infty_x} \leq C  \left( \epsilon \left( \frac{\epsilon}{\mu^{\theta}} T \right)^{\frac{1}{2p-1}} \right)^{\frac{2p-1}{p}}  \norm{u_0}_{H^{\frac{s+1}{2}}_x} + C \left( \epsilon \left( \frac{\epsilon}{\mu^{\theta}} \right)^{\frac{1}{2p-1}} T \right)^{\frac{2p-1}{p}} \norm{J^{s} G}_{L^\infty_T L^{1}_x}.
\]
\end{cor}

\subsection{Strichartz estimates for System \eqref{eq:abcd} when $n=2$}
We recall the phase $\psi$ for System \eqref{eq:abcd}:
\[
\psi(y) = y \frac{1-ay^2}{\sqrt{(1+by^2)(1+dy^2)}}.
\]
We recall from Section \ref{sec:vanish_derivative_abcd_phase}  that when $bd \neq 0$ we can define $a_{0} \in (\frac{-bd}{2b+2d},0)$ as the unique solution on $(\frac{-bd}{2b+2d},0)$ of
\[
9a_{0}^4(b^2 - bd + d^2) + 2a_{0}^3(b+d)(4b^2 - bd + 4d^2) + 6a_{0}^2bd(2b^2 + bd + 2d^2) + 6a_{0}(b+d)b^2d^2 + b^3d^3 = 0.
\] 

We first provide Strichartz estimates that are uniform with respect to $\mu$. It also covers the case when $\psi'$ has a zero.

\begin{prop}\label{strichartzsystem2d_psi'_vanishes}
Let $n=2$ and $a,b,d \in \R^{3}$ be such that $a \leq 0$, $b,d \geq 0$ and $(b,d) \neq (-a,-a)$. Define $p=3$ when $bd \neq 0$ and $a=a_{0}$ and $p=2$ else. Define $\psi$ through \eqref{abcd_phase} and $(\alpha,l)$ through Table \ref{table_value_alplha_psi_abcd}. Let $\gamma \in \N^{2}$. Define $\sigma \in \R$ to be such that $\sigma > 2-\frac1p$ when $a<0$ and $\sigma=\frac{2p-2-\alpha}{p}$ when $a=0$. Then there exists a constant $C>0$ such that for any $\mu \in (0,1]$ and any $T>0$
\begin{align*}
&\left\| \mathrm{e}^{\pm \frac{it}{\sqrt{\mu}} \psi(\sqrt{\mu} |D|)} \frac{\partial^{\gamma}}{|D|^{|\gamma|}} f \right\|_{L^{2p}_{t}([0,T];L^{\infty}_{x})} \leq C \| f \|_{H^{\frac{\sigma}{2}}},\\
&\left\| \int_{0}^{t} \mathrm{e}^{\pm \frac{i(\tau-t)}{\sqrt{\mu}} \psi(\sqrt{\mu} |D|)} \frac{\partial^{\gamma}}{|D|^{|\gamma|}}F(\tau,\cdot) d\tau \right\|_{L^{2p}_{t}([0,T];L^{\infty}_{x})} \leq C  \| J^{\sigma} F \|_{L^{\frac{2p}{2p-1}}_{t} \left( [0,T];L^{1}_{x} \right)}.
\end{align*}
\end{prop}

\begin{proof}
We know from Lemma \ref{deriv1_phaseabcd} and Lemma \ref{deriv2_phaseabcd} that if $bd = 0$ or $a \neq a_{0}$ we have $|\psi'|+|\psi''|>0$ on $\R$ whereas if $bd \neq 0$ and $a = a_{0}$ we have $|\psi'|+|\psi''|+|\psi'''|>0$ on $\R$. Let $\chi$ be a smooth compactly supported function whose support is small enough and that is equal to $1$ near $0$. Let $\tilde \chi$ be a smooth compactly supported function that is equal to $1$ near $0$ on a large enough ball. Fix $\eta>0$ small enough.

We begin with the low frequencies. Using Lemma \ref{lem:disp2dlowfreq}-(2) (with $s=\frac1p-2+\eta$ or $s=\frac1p-2-\eta$) together with Lemma \ref{lem:besselprop} we note that
\begin{align*}
\left\| \mathrm{e}^{\pm \frac{it}{\sqrt{\mu}} \psi(\sqrt{\mu} |D|)} \tilde \chi(\sqrt{\mu} |D|) \chi(\sqrt{\mu} |D|)  \frac{\partial^{\gamma}}{|D|^{|\gamma|}} g \right\|_{L^{\infty}} &\lesssim \frac{1}{|t|^{\frac1p}} \sum_{2^{k} \lesssim \sqrt{\mu}} \left( \frac{2^{k}}{\sqrt{\mu}} \right)^{\eta} \| |D|^{2-\frac1p-\eta} g \|_{L^{1}}\\
&+ \frac{1}{|t|^{\frac1p}} \sum_{2^{k} \gtrsim \sqrt{\mu}} \left( \frac{2^{k}}{\sqrt{\mu}} \right)^{-\eta} \| |D|^{2-\frac1p+\eta} g \|_{L^{1}}\\
&\lesssim \frac{1}{|t|^{\frac1p}} \| J^{2-\frac1p+\eta} g \|_{L^{1}}.
\end{align*}
Then we take care of the intermediate frequencies. Using Lemma \ref{lem:disp2intermedfreq2} (with $s=\frac1p-2$) together with Lemma \ref{lem:besselprop}  we obtain that
\[
\left\| \mathrm{e}^{-\frac{it}{\sqrt{\mu}} \psi(\sqrt{\mu} |D|)} \tilde \chi(\sqrt{\mu} |D|) (1- \chi(\sqrt{\mu} |D|))  \frac{\partial^{\gamma}}{|D|^{|\gamma|}}  g \right\|_{L^{\infty}} \lesssim \frac{1}{|t|^{\frac1p}} \| J^{2-\frac1p} g \|_{L^{1}}.
\]
Finally we study the high frequencies. We note that when $a<0$ then $\psi'$ does not converge to $0$ at $\infty$ so that one can use Lemma \ref{lem:disp2highfreq2}-(2) (with $s=\frac1p-2-\eta$) together with Lemma \ref{lem:besselprop} to get
\begin{align*}
\left\| \mathrm{e}^{-\frac{it}{\sqrt{\mu}} \psi(\sqrt{\mu} |D|)} \tilde \chi(\sqrt{\mu} |D|) (1- \chi(\sqrt{\mu} |D|))  \frac{\partial^{\gamma}}{|D|^{|\gamma|}} g \right\|_{L^{\infty}} &\lesssim \frac{1}{|t|^{\frac1p}} \sum_{2^{k} \gtrsim \sqrt{\mu}} \left( \frac{2^{k}}{\sqrt{\mu}} \right)^{-\eta} \| |D|^{2-\frac1p+\eta} g \|_{L^{1}}\\
&\lesssim \frac{1}{|t|^{\frac1p}} \| J^{2-\frac1p+\eta} g \|_{L^{1}}.
\end{align*}
When $a=0$ (and in that case $\alpha=-3$ or $-5$) we use instead Lemma \ref{lem:disp2highfreq1}-(2) (with $s=\frac{\alpha-2p-2}{p}$) and obtain
\[
\left\| \mathrm{e}^{-\frac{it}{\sqrt{\mu}} \psi(\sqrt{\mu} |D|)} \tilde \chi(\sqrt{\mu} |D|) (1- \chi(\sqrt{\mu} |D|))  \frac{\partial^{\gamma}}{|D|^{|\gamma|}}  g \right\|_{L^{\infty}} \lesssim \frac{1}{|t|^{\frac1p}} \| J^{\frac{2p-2-\alpha}{p}} g \|_{L^{1}}.
\]

Gathering the previous bounds we obtain the global dispersive estimate
\[
\left\| \mathrm{e}^{\pm \frac{it}{\sqrt{\mu}} \psi(\sqrt{\mu} |D|)}  \frac{\partial^{\gamma}}{|D|^{|\gamma|}} g \right\|_{L^{\infty}} \lesssim \frac{1}{|t|^{\frac1p}} \| J^{\sigma} g \|_{L^{1}}
\]
and the Strichartz estimates follow from a $T^{\ast} T$ argument.

\end{proof}

Then we consider the case when $\psi'$ is nonvanishing and $\psi''$ has a zero on $\R^{\ast}_{+}$.

\begin{prop}\label{strichartzsystem2d_5/6}
Let $n=2$ and $a,b,d \in \R^{3}$ be such that $a \leq 0$, $b,d \geq 0$ and $(b,d) \neq (-a,-a)$. Assume that $bd = 0$ and $a \in (-\tfrac{b+d}{2},0)$ or $bd \neq 0$ and $a<a_{0}$. Define $\psi$ through \eqref{abcd_phase} and $(\alpha,l)$ through Table \ref{table_value_alplha_psi_abcd}. Let $\beta=1$ if $2a +b +d \neq 0$ and $\beta=3$ else. Let $\gamma \in \N^{2}$. Define $\sigma \in \R$ to be such that $\sigma = \frac{5 - 2 \alpha}{6}$ when $\alpha =-5$ or $\alpha=-3$ and $\sigma=\frac12$ when $\alpha=0$. Set $p=\frac65$. Then there exists a constant $C>0$ such that for any $\mu \in (0,1]$ and any $T>0$
\begin{align*}
&\left\| \mathrm{e}^{\pm \frac{it}{\sqrt{\mu}} \psi(\sqrt{\mu} |D|)} \frac{\partial^{\gamma}}{|D|^{|\gamma|}} |D| f \right\|_{L^{2p}_{t}([0,T];L^{\infty}_{x})} \leq C \mu^{-\tfrac{\beta+1}{5} \frac{1}{2p}} \| f \|_{H^{\frac{\sigma}{2}+1}},\\
&\left\| \int_{0}^{t} \mathrm{e}^{\pm \frac{i(\tau-t)}{\sqrt{\mu}} \psi(\sqrt{\mu} |D|)} \frac{\partial^{\gamma}}{|D|^{|\gamma|}} |D| F(\tau,\cdot) d\tau \right\|_{L^{2p}_{t}([0,T];L^{\infty}_{x})} \hspace{-0.5cm} \leq C \mu^{-\tfrac{\beta+1}{5} \frac1p} \| J^{\sigma +1} F \|_{L^{\frac{2p}{2p-1}}_{t} \left( [0,T];L^{1}_{x} \right)}.
\end{align*}
\end{prop}

\begin{proof}
Referring to Table \ref{table_value_alplha_psi_abcd} we note that in that case we have $(\alpha,l,\beta)=(0,0,1)$ (when $bd= 0$, $a \in (-\tfrac{b+d}{2},0)$), $(\alpha,l,\beta)=(-3,\sqrt{\tfrac{a^2}{bd}},1)$ (when $abd \neq 0$, $a<a_{0}$, $ab+2bd+ad \neq 0$ and $2a+b+d \neq 0$), $(\alpha,l,\beta)=(-3,\sqrt{\tfrac{a^2}{bd}},3)$ (when $abd \neq 0$ and $2a+b+d=0$) or $(\alpha,l,\beta)=(-5,\sqrt{\tfrac{a^2}{bd}},1)$ (when $abd \neq 0$ and $ab+2bd+ad=0$). We know from Lemma \ref{deriv1_phaseabcd} and Lemma \ref{deriv2_phaseabcd} that $\psi'>0$ and $|\psi''|+|\psi'''|>0$ on $\R$. Let $\chi$ be a smooth compactly supported function whose support is small enough and that is equal to $1$ near $0$. Let $\tilde \chi$ be a smooth compactly supported function that is equal to $1$ near $0$ on a large enough ball. Let $g \in S(\R)$.

We begin with the low frequencies. We use Lemma \ref{lem:disp2dlowfreq}-(3) (with $s = \frac{2 \beta - 5}{6}$) and get
\[
\left\| \mathrm{e}^{\pm \frac{it}{\sqrt{\mu}} \psi(\sqrt{\mu} |D|)} \tilde \chi(\sqrt{\mu} |D|) \chi(\sqrt{\mu} |D|)  \frac{\partial^{\gamma}}{|D|^{|\gamma|}}  |D|^{\frac{2 \beta - 5}{6}} g \right\|_{L^{\infty}} \lesssim \frac{\mu^{-\frac{\beta+1}{5} \frac56}}{|t|^{\frac56}} \| g \|_{L^{1}}.
\]
Then we take care of the intermediate frequencies. Using Lemma \ref{lem:disp2intermedfreq1} (with $s=\frac{2\beta-5}{6}$) we obtain that
\[
\left\| \mathrm{e}^{-\frac{it}{\sqrt{\mu}} \psi(\sqrt{\mu} |D|)} \tilde \chi(\sqrt{\mu} |D|) (1- \chi(\sqrt{\mu} |D|))  \frac{\partial^{\gamma}}{|D|^{|\gamma|}}  |D|^{\frac{2\beta-5}{6}} g \right\|_{L^{\infty}} \lesssim \frac{\mu^{-\frac{\beta+1}{5} \frac56}}{|t|^{\frac56}} \| g \|_{L^{1}}.
\]
Finally we study the high frequencies. When $\alpha=0$ (remember that $\beta=1$ in that case) we use Lemma \ref{lem:disp2highfreq1}-(2) (with $s=-\frac13$) and Lemma \ref{lem:Rieszhighfreq} so that
\begin{align*}
\left\| \mathrm{e}^{-\frac{it}{\sqrt{\mu}} \psi(\sqrt{\mu} D)} (1-\tilde \chi(\sqrt{\mu} |D|))  \frac{\partial^{\gamma}}{|D|^{|\gamma|}}  |D|^{-\frac12} g \right\|_{L^{\infty}} &= \mu^{\frac{1}{12}} \left\| \mathrm{e}^{-\frac{it}{\sqrt{\mu}} \psi(\sqrt{\mu} D)} (1-\tilde \chi(\sqrt{\mu} |D|)) \left( \sqrt{\mu} |D| \right)^{-\frac16} |D|^{-\frac13}  \frac{\partial^{\gamma}}{|D|^{|\gamma|}}  g \right\|_{L^{\infty}}\\
&\lesssim \frac{\mu^{\frac{1}{10} \frac56} \mu^{-\frac12 \frac56}}{|t|^{\frac56}} \| g \|_{L^{1}} = \frac{\mu^{-\frac25 \frac56}}{|t|^{\frac56}} \| g \|_{L^{1}}.
\end{align*}
When $\alpha=-3$ or $\alpha=-5$ we use Lemma \ref{lem:disp2highfreq2}-(3) (with $s=\frac{2 \alpha - 5}{6}$) and get
\[
\left\| \mathrm{e}^{-\frac{it}{\sqrt{\mu}} \psi(\sqrt{\mu} |D|)} (1- \chi(\sqrt{\mu} |D|))  \frac{\partial^{\gamma}}{|D|^{|\gamma|}}  |D|^{\frac{2 \alpha - 5}{6}} g \right\|_{L^{\infty}} \lesssim \frac{\mu^{-\frac{\alpha+1}{6}}}{|t|^{\frac56}} \| g \|_{L^{1}}.
\]
Gathering the previous bounds we obtain the global dispersive estimate
\[
\left\| \mathrm{e}^{\pm \frac{it}{\sqrt{\mu}} \psi(\sqrt{\mu} |D|)}  \frac{\partial^{\gamma}}{|D|^{|\gamma|}}  |D| g \right\|_{L^{\infty}} \lesssim \frac{\mu^{-\frac{\beta+1}{5} \frac56}}{|t|^{\frac56}} \| J^{\sigma+1} g \|_{L^{1}}
\]
and the Strichartz estimates follow from a $T^{\ast} T$ argument.
\end{proof}

Finally we consider the case when $\psi'$ and $\psi''$ are nonvanishing on $\R^{\ast}_{+}$.

\begin{prop}\label{strichartzsystem2d_1}
Let $n=2$ and $a,b,d \in \R^{3}$ be such that $a \leq 0$, $b,d \geq 0$, $(b,d) \neq (-a,-a)$, $bd=0$ and $a \in (-\infty,-\tfrac{b+d}{2}] \cup \{0\}$. Define $\psi$ through \eqref{abcd_phase} and $(\alpha,l)$ through Table \ref{table_value_alplha_psi_abcd}. Let $\beta=1$ if $2a +b +d \neq 0$ and $\beta=3$ else. Let $\gamma \in \N^{2}$. Let $\chi$ be a smooth compactly supported function. Define $\sigma \in \R$ to be such that $\sigma = \max(-\alpha,0)$. Then there exists a constant $C>0$ such that for any $\mu \in (0,1]$, any $\lambda>0$ and any $T>0$
\[
\left\| \mathrm{e}^{\pm \frac{it}{\sqrt{\mu}} \psi(\sqrt{\mu} |D|)} \frac{\partial^{\gamma}}{|D|^{|\gamma|}} \chi(\lambda^{-1}|D|) |D|^{\frac{\beta-1}{2}} f \right\|_{L^{2}_{t}([0,T];L^{\infty}_{x})} \leq C \mu^{-\tfrac{\beta+1}{8}} \sqrt{\log \left( 1 + \mu^{\frac{\beta+1}{4}} \lambda^{\frac{\beta+3}{2}} T \right) }  \| f \|_{H^{\frac{\sigma}{2}+\frac{\beta-1}{4}}},
\]
and if one define
\[
S(F) :=  \int_{0}^{t} \mathrm{e}^{\pm \frac{i(\tau-t)}{\sqrt{\mu}} \psi(\sqrt{\mu} |D|)} \frac{\partial^{\gamma}}{|D|^{|\gamma|}} \chi(\lambda^{-1}|D|) |D|^{\frac{\beta-1}{2}} F(\tau,\cdot) d\tau,
\]
then
\[
\left\| S(F) \right\|_{L^{2}_{t}([0,T];L^{\infty}_{x})} \leq C \mu^{-\tfrac{\beta+1}{4}} \log \left( 1 + \mu^{\frac{\beta+1}{4}} \lambda^{\frac{\beta+3}{2}} T \right) \| J^{\sigma + \frac{\beta-1}{2}} F \|_{L^{2}_{t} \left( [0,T];L^{1}_{x} \right)}.
\]
\end{prop}

\begin{proof}
Referring to Table \ref{table_value_alplha_psi_abcd} we note that in that case $l=0$ and we have $(\alpha,\beta) = (1,1)$ (when $b=d=0$ and $a < 0$), $(\alpha,\beta) = (0,1)$ (when $bd=0$, $b+d >0$ and $a < -\frac{b+d}{2}$), $(\alpha,\beta) = (0,3)$ (when $bd=0$, $b+d >0$ and $a = -\frac{b+d}{2}$) or $(\alpha,\beta) = (-4,1)$ (when $bd=0$, $b+d >0$ and $a = 0$). We know from Lemma \ref{deriv1_phaseabcd} and Lemma \ref{deriv2_phaseabcd} that $\psi'>0$ on $\R$ and $\psi''>0$ on $\R^{\ast}_{+}$. Let $\tilde \chi$ be a smooth compactly supported function that is equal to $1$ near $0$. Let $g \in S(\R)$.
We begin with the low frequencies. We use Lemma \ref{lem:disp2dlowfreq}-(4) (with $s = \frac{\beta-1}{2}$) and get
\[
\left\| \mathrm{e}^{\pm \frac{it}{\sqrt{\mu}} \psi(\sqrt{\mu} |D|)} \tilde \chi(\sqrt{\mu} |D|)  \frac{\partial^{\gamma}}{|D|^{|\gamma|}}  |D|^{\frac{\beta-1}{2}} g \right\|_{L^{\infty}} \lesssim \frac{\mu^{-\frac{\beta+1}{4}}}{|t|} \| g \|_{L^{1}}.
\]
Then we study the high frequencies. When $\alpha=1$ (remember that $\beta=1$ in that case) we use Lemma \ref{lem:disp2highfreq1}-(1) (with $s=\alpha$) and, summing for all $k \in \mathbb{Z}$ such that $2^{k} \gtrsim 1$, we obtain that
\[
\left\| \mathrm{e}^{-\frac{it}{\sqrt{\mu}} \psi(\sqrt{\mu} D)} (1- \tilde \chi(\sqrt{\mu} |D|))  \frac{\partial^{\gamma}}{|D|^{|\gamma|}} g \right\|_{L^{\infty}} \lesssim \frac{\mu^{-\frac12}}{|t|} \| g \|_{L^{1}}.
\]
When $\alpha=0$ or $\alpha=-4$ we use Lemma \ref{lem:disp2highfreq1}-(4) (with $s=\alpha$) and get
\[
\left\| \mathrm{e}^{-\frac{it}{\sqrt{\mu}} \psi(\sqrt{\mu} |D|)} (1- \tilde \chi(\sqrt{\mu} |D|))  \frac{\partial^{\gamma}}{|D|^{|\gamma|}}  |D|^{\alpha} g \right\|_{L^{\infty}} \lesssim \frac{\mu^{-\frac{\alpha+1}{2}}}{|t|} \| g \|_{L^{1}}.
\]
Gathering the previous bounds we obtain the global dispersive estimate
\begin{equation}\label{eq:disp-estim-order-1}
\left\| \mathrm{e}^{\pm \frac{it}{\sqrt{\mu}} \psi(\sqrt{\mu} |D|)}  \frac{\partial^{\gamma}}{|D|^{|\gamma|}}  |D|^{\frac{\beta-1}{2}} g \right\|_{L^{\infty}} \lesssim \frac{\mu^{-\frac{\beta+1}{4}}}{|t|} \| J^{\sigma+\frac{\beta-1}{2}} g \|_{L^{1}}.
\end{equation}
Then we perform localized Strichartz estimates as in \cite[Proposition 3]{Melinand2024_wiley}. We briefly explain how it works. Let define $S$ as
\[
\begin{array}{ccccc}
T & : & L^{2}_{t}(0,T, L^{1}_{x}(\R^{2})) & \to & L^{2}(\R^{2})\\
 & & F & \mapsto & \displaystyle{\int_{0}^{T}} \mathrm{e}^{\mp i \frac{\tau}{\sqrt{\mu}} \psi(\sqrt{\mu} |D|)} J^{-\frac{\sigma}{2}-\frac{\beta-1}{4}} |D|^{\frac{\beta-1}{4}} \chi(\lambda^{-1} |D|)  F(\tau) d\tau.
\end{array}
\]
Then we note that for any $f \in L^{2}(\R^{2})$
\[
\| T^{\ast} f \|_{L^{2}_{t}(0,T;L^{\infty})}^{2} \leq \sup_{\| G \|_{L^{2}_{t} L^{1}_{x}} \leq 1} \int_{[0,T]^{2}} \left\| \mathrm{e}^{\mp i \frac{t-\tau}{\sqrt{\mu}} \psi(\sqrt{\mu} |D|)} J^{-\sigma-\frac{\beta-1}{2}} |D|^{\frac{\beta-1}{2}} \chi^2(\lambda^{-1} |D|) G(\tau,\cdot) \right\|_{L^{\infty}} \| G(t,\cdot) \|_{L^{1}} dt d\tau
\]
so that using on one hand \eqref{eq:disp-estim-order-1} and on the other hand Bernstein's Lemma we get
\[
\| T^{\ast} f \|_{L^{2}_{t}(0,T;L^{\infty})}^{2} \leq \sup_{\| G \|_{L^{2}_{t} L^{1}_{x}} \leq 1} \int_{[0,T]^{2}} \min \left( \frac{1}{\mu^{\frac{\beta+1}{4}} |t-\tau|} , \lambda^{2+\frac{\beta-1}{2}} \right) \| G(t,\cdot) \|_{L^{1}} \| G(\tau,\cdot) \|_{L^{1}} dt d\tau
\]
so that the first bound follows from Schur's test. The second bound follows similarly.
\end{proof}

We can now obtain a bound on $\norm{\partial_x \zeta}_{L^1_TL^\infty_x}$. We introduce a general linear inhomogeneous dispersive initial value problem of the form

\begin{align}\label{eq:inhom_lin_sys_2d}
    \begin{dcases}
         \partial_t u \pm \frac{i}{\sqrt{\mu}} \psi(\sqrt{\mu} |D|)  u = \epsilon G,\\
         u(x,0) = u_{0}(x).
    \end{dcases}
\end{align}

In the case when $|\psi'|+|\psi''|$ vanishes at one point one can similarly prove as in Corollary \ref{cor:boundedness_gen_whitham} the following result.

\begin{cor}\label{cor:boundedness_gen_abcd2d_p_neq_1}
Assume that we are under the assumption of Proposition \ref{strichartzsystem2d_psi'_vanishes} or Proposition \ref{strichartzsystem2d_5/6}. Define $\theta = 0$ if $p=2$ or $3$, $\theta = \frac25$ if $2a + b + d \neq 0$ and $p=\frac65$ and $\theta = \frac45$ if $2a + b + d = 0$ and $p=\frac65$. Let $\epsilon,\mu \in (0,1]$ and $T>0$. Assume that $J^{\sigma+1} G \in C([0,T];L^{1}_{x}(\R))$ and let $u \in C([0,T];H^{\frac{\sigma+1}{2}}_{x}(\R))$ be a solution to \eqref{eq:inhom_lin_sys_2d}. Then there exists a constant $C>0$ independent of $\mu$, $\epsilon$, $\zeta$ and $G$ such that
\[
      \epsilon \left\| \frac{\partial^{\gamma}}{|D|^{\gamma}} |D| u \right\|_{L^1_TL^\infty_x} \leq C  \left( \epsilon \left( \frac{\epsilon}{\mu^{\theta}} T \right)^{\frac{1}{2p-1}} \right)^{\frac{2p-1}{p}}  \norm{u_0}_{H^{\frac{\sigma+1}{2}}_x} + C \left( \epsilon \left( \frac{\epsilon}{\mu^{\theta}} \right)^{\frac{1}{2p-1}} T \right)^{\frac{2p-1}{p}} \norm{J^{\sigma+1} G}_{L^\infty_T L^{1}_x}.
\]
\end{cor}

We now consider the case when $\psi'$ and $\psi''$ are nonvanishing on $\R^{\ast}_{+}$.

\begin{cor}\label{cor:boundedness_gen_abcd2d_p_equal_1}
Assume that we are under the assumption of Proposition \ref{strichartzsystem2d_1}. Let $\beta=1$ if $2a +b +d \neq 0$ and $\beta=3$ else. Define $\theta = \frac{\beta+1}{4}$. Let $\epsilon,\mu \in (0,1]$ and $T>0$. Let $\gamma \in \N^{2}$. Let $s>2+\frac{\beta+3}{2}$. Assume that $J^{\sigma+1} G \in C([0,T];L^{1}_{x}(\R))$ and let $u \in C([0,T];H^{\max(\frac{\sigma+1}{2},s)}_{x}(\R))$ be a solution to \eqref{eq:inhom_lin_sys_2d}. Then there exists a constant $C>0$ independent of $\mu$, $\epsilon$, $\zeta$ and $G$ such that
\begin{align*}
      \epsilon \left\| \frac{\partial^{\gamma}}{|D|^{\gamma}} |D| u \right\|_{L^1_TL^\infty_x} \leq &C  \sqrt{\epsilon^2 \mu^{-\tfrac{\beta+1}{4}} T \log \left( 1 + \frac{\mu^{\tfrac{\beta+1}{4}}}{\epsilon^2} T \right)} \norm{u_0}_{H^{\frac{\sigma+1}{2}}_x}\\
      &+ C \epsilon^2 T \mu^{-\tfrac{\beta+1}{4}} \log \left( 1 + \frac{\mu^{\tfrac{\beta+1}{4}}}{\epsilon^2} T \right) \norm{J^{\sigma+1} G}_{L^\infty_T L^{1}_x}\\
      &+ C \epsilon^2 T \| u \|_{L^{\infty}_{T} H^{s}}.
\end{align*}
\end{cor}

\begin{proof}
Let $\chi$ be a smooth compactly supported function that is equal to $1$ near $0$. We have
\[
\epsilon \left\| \frac{\partial^{\gamma}}{|D|^{\gamma}} |D| u \right\|_{L^1_TL^\infty_x} \leq \epsilon \left\| \frac{\partial^{\gamma}}{|D|^{\gamma}} |D| \chi(\epsilon^{\frac{4}{\beta+3}} |D|) u \right\|_{L^1_TL^\infty_x}  + \epsilon \left\| \frac{\partial^{\gamma}}{|D|^{\gamma}} |D| (1-\chi(\epsilon^{\frac{4}{\beta+3}} |D|)) u \right\|_{L^1_TL^\infty_x}.
\] 
Then we using Proposition \ref{strichartzsystem2d_1} with $\lambda=\epsilon^{-\frac{4}{\beta+3}}$ and the strategy used in the proof of Corollary \ref{cor:boundedness_gen_whitham} we obtain that
 \begin{align*}
      \epsilon \left\| \frac{\partial^{\gamma}}{|D|^{\gamma}} |D| \chi(\epsilon^{\frac{4}{\beta+3}} |D|) u \right\|_{L^1_TL^\infty_x} \leq &C  \sqrt{\epsilon^2 \mu^{-\tfrac{\beta+1}{4}} T \log \left( 1 + \frac{\mu^{\tfrac{\beta+1}{4}}}{\epsilon^2} T \right)} \norm{u_0}_{H^{\frac{\sigma+1}{2}}_x}\\
      &+ C \epsilon^2 T \mu^{-\tfrac{\beta+1}{4}} \log \left( 1 + \frac{\mu^{\tfrac{\beta+1}{4}}}{\epsilon^2} T \right) \norm{J^{\sigma+1} G}_{L^\infty_T L^{1}_x}.
\end{align*}
Finally using Lemma \ref{lem:Rieszhighfreq}
 \begin{align*}
      \epsilon \left\| \frac{\partial^{\gamma}}{|D|^{\gamma}} |D| (1-\chi(\epsilon^{\frac{4}{\beta+3}} |D|)) u \right\|_{L^1_TL^\infty_x} &\leq C \epsilon^2 \norm{|D|^{1+\frac{\beta+3}{2}} u}_{L^1_T L^\infty_x}\\
      &\leq C \epsilon^2 T \norm{|D|^{1+\frac{\beta+3}{2}} u}_{L^\infty_T L^\infty_x}
\end{align*}
and the bound follows from Sobolev embedding theorem.
\end{proof}

\section{The general dispersive equation \eqref{eq:gen_whit}}\label{sec:gen_disp_eq}

\subsection{Energy estimates for \eqref{eq:gen_whit}}\label{sec:energy_gen_disp_eq}

We state a priori estimates.

\begin{prop}\label{prop:energy1_whitham}
    Let $s>\frac{3}{2}$ and $\epsilon,\mu \in (0,1]$. Let $T > 0$. Then for any solution $\zeta \in C([0,T];H^r(\R))$ to \eqref{eq:gen_whit} on the time interval $[0,T]$ we have
     \begin{equation}\label{eq:gronwall_whitham}
         \norm{\zeta(t)}_{H^s_x}
         \le
         \mathrm{e}^{c \epsilon \int_0^t \norm{\partial_x \zeta(\tau)}_{L^\infty_x} \!\d \tau} \norm{\zeta_0}_{H^s_x}
     \end{equation}
     for some constant $c>0$ that only depends on $s$. 
\end{prop}
\begin{proof}
   We only provide energy estimates. See for instance the proof of \cite[Corollary 4.3]{PSTT_2026} for more details. From \eqref{eq:gen_whit}, we have 
    \begin{align*}
         \frac{1}{2}\frac{\d}{\d t} (\norm{\zeta}_{H^s_x}^2) 
         &= - \scalarprod{J^s \zeta}{J^s \varphi(\sqrt{\mu}D) \partial_x \zeta}_{L^2_x} - \epsilon \scalarprod{J^s \zeta}{[J^s ,\zeta]\partial_x \zeta}_{L^2_x} -\epsilon \scalarprod{J^s \zeta}{\zeta J^s \partial_x \zeta}_{L^2_x}.
    \end{align*}
    The bound follows from Gr\"onwall's lemma and Kato-Ponce commutator estimates \eqref{eq:kato_ponce}. 
\end{proof}

\subsection{Proof of Theorem \ref{thm:main_w}} \label{sec:proof_of_main_w}
The strategy of the proof is shown in \cite[Section 4.3]{PSTT_2026}, but for the convenience of the reader, we include the main steps. To prove Theorem \ref{thm:main_w}, one would need to combine the estimates in Corollary \ref{cor:boundedness_gen_whitham} and Proposition \ref{prop:energy1_whitham} with a bootstrap argument.

\begin{proof}[Proof of the Theorem \ref{thm:main_w}]
A local well-posedness result for equation \eqref{eq:gen_whit} can be obtained by following the approach of \cite{Abdelouhab1989}, where continuous dependence on the initial data can be established via a Bona–Smith argument \cite{Bona1975}:
    \begin{prop}\label{prop:existence_whitham}
        Let $s>\frac{3}{2}$, $\epsilon,\mu \in (0,1]$, and $\zeta_0 \in H^{s}(\R)$. Then there exists a positive time $T = T(\norm{\zeta_0}_{H^s_x})$, decreasing with respect to its argument, such that there is a unique $\zeta \in C([0, T ] ; H^s(\R))$ solving \eqref{eq:gen_whit} with initial condition $\zeta(0) = \zeta_0$. Moreover,
        \begin{align*}
            \sup_{t\in [0,T]} \norm{\zeta(t)}_{H^s_x} \lesssim\norm{\zeta_0}_{H^s_x},
        \end{align*}
        and the flow map is continuously dependent on the initial datum.  Furthermore, higher regularity persists. That is, if $\zeta_0 \in H^r(\R)$ for some $r > s$, then $\zeta$ belongs to the space $C([0, T ] ; H^r(\R))$ (with the same $T$).
    \end{prop}

It suffices to prove  that the time of existence is of order $\epsilon^{-1} (\mu^{\theta}/\epsilon)^{\frac{1}{2p-1}}$ as the uniqueness, continuous dependence on the data, and persistence of higher regularity are local-in-time properties and are therefore consequences of Proposition \ref{prop:existence_whitham} (see \cite[Remarks 4.8--4.10]{PSTT_2026}).

From Proposition \ref{prop:existence_whitham}, it follows that for any initial datum $\zeta_0 \in H^s(\R)$, for $s> \frac{3}{2}$, there exists a solution $\zeta \in C([0,T^\ast);H^s(\R))$ to \eqref{eq:gen_whit}, where the maximal existence time satisfies $T^\ast \geq T(\norm{\zeta_0}_{H^s_x})$. Here, $T$ is decreasing with respect to its argument. Furthermore, the solution satisfies the blow-up alternative:    
\begin{align*}
        \text{If } \ \ T^\ast <\infty, \text{ then } \limsup_{t\nearrow T^\ast} \norm{\zeta(t)}_{H^s_x} = \infty
    \end{align*}
    (see, e.g., \cite[Section 5.2]{Iorio2001}).

Combining estimates from Corollary \ref{cor:boundedness_gen_whitham} and Proposition \ref{prop:energy1_whitham} together with a bootstrap argument we obtain the desired existence time. We refer the reader to \cite[Lemma 4.7]{PSTT_2026} for a detailed proof.

\end{proof}

\section{The Boussinesq systems \eqref{eq:abcd} when $n=1$}\label{sec:bous1d}

In this section we provide a proof of Theorem \ref{thm:wellposedness_sys1dabcd}. We define the norm $\| \; \|_{X^{s}_{\mu}}$ through 
\[
     \| (\zeta,u) \|_{X^{s}_{\mu}}^{2} = \int_{\R}  \left| J^s \zeta \right|^2 + \mu b \left| J^s \partial_{x} \zeta \right|^2 + \int_{\R}  \left| J^s u \right|^2 + \mu d \left| J^s \partial_{x} u \right|^2
\]
and the associated functional space
\[
X^{s}_{\mu}(\R) = \left\{ (\zeta,u) \in H^{s}(\R)^{2} : \| (\zeta,u) \|_{X^{s}_{\mu}} < \infty \right\}.
\]
We proved in Proposition \ref{prop:existence_abcd} that there exists $T_{0}>0$ that only depends on $M$ and a unique maximal solution $(\zeta, u) \in \mathcal{C}([0,\tfrac{T_{0}}{\epsilon}];X^{s}_{\mu}(\R))$ of \eqref{eq:abcd}. Furthermore there exists a constant $C$ that only depends on $M$ and $s$ such that for any $t \in [0,\tfrac{T_{0}}{\epsilon}]$ we have
\begin{equation}\label{eq:estim_energy_abcd_1d}
\| (\zeta,u)(t,\cdot) \|_{X^{s}_{\mu}} \leq \| (\zeta_{0},u_{0})(t,\cdot) \|_{X^{s}_{\mu}} \exp \left( C \epsilon \int_{0}^{t} \| (\partial_{x} \zeta, \partial_{x} u)(s,\cdot) \|_{L^{\infty}} ds \right).
\end{equation}
Then from Duhamel's principle we get that
\[
\begin{pmatrix} \zeta \\ u \end{pmatrix}(t) = e^{-t A(\partial_{x})} \begin{pmatrix} \zeta_{0} \\ u_{0} \end{pmatrix} + \epsilon \int_{0}^{t} e^{( \tau-t) A(\partial_{x})} F(\tau) d\tau
\]
where 
\[
A(\partial_{x}) = \begin{pmatrix} 0 & \frac{\partial_{x} + a \mu \partial_{x}^{3}}{1-b \mu \partial^2_{x}} \\ \frac{\partial_{x} + a \mu \partial_{x}^{3}}{1-d \mu \partial^2_{x}} & 0 \end{pmatrix}  \text{   ,   } e^{tA(\partial_{x})} = \begin{pmatrix} \cos \left( \frac{t}{\sqrt{\mu}} \psi(\sqrt{\mu} D) \right) & \sqrt{\frac{1-d \mu \partial^2_{x}}{1-b \mu \partial^2_{x}}} \sin \left( \frac{t}{\sqrt{\mu}} \psi(\sqrt{\mu} D) \right) \\ \sqrt{\frac{1-b \mu \partial^2_{x}}{1-d \mu \partial^2_{x}}}  \sin \left( \frac{t}{\sqrt{\mu}} \psi(\sqrt{\mu} D) \right) & \cos \left(\frac{t}{\sqrt{\mu}} \psi(\sqrt{\mu} D)\right) \end{pmatrix}
\]
and
\[
F = - \begin{pmatrix} (1-b \mu \partial_{x}^{2})^{-1} \left( u \partial_{x} \zeta + \tfrac12 \zeta \partial_{x} u \right)\\ (1-d \mu \partial_{x}^{2})^{-1} \left( u \partial_{x} u + \tfrac12 \zeta \partial_{x} \zeta \right) \end{pmatrix}
\]
so that
\begin{align*}
\zeta(t,\cdot) = &\cos \left( \frac{t}{\sqrt{\mu}} \psi(\sqrt{\mu} D) \right) \zeta_{0} - \sin \left( \frac{t}{\sqrt{\mu}} \psi(\sqrt{\mu} D) \right) \sqrt{\frac{1-d \mu \partial^2_{x}}{1-b \mu \partial^2_{x}}} u_{0}\\
&- \epsilon \int_{0}^{t} \cos \left( \frac{\tau-t}{\sqrt{\mu}} \psi(\sqrt{\mu} D)  \right) (1-b \mu \partial_{x}^{2})^{-1} \left( u \partial_{x} \zeta + \tfrac12 \zeta \partial_{x} u \right)(s,\cdot) ds\\
&- \epsilon \int_{0}^{t} \sin \left( \frac{\tau-t}{\sqrt{\mu}} \psi(\sqrt{\mu} D)  \right) (1 - b \mu \partial_{x}^{2})^{-\frac12}(1 - d \mu \partial_{x}^{2})^{-\frac12} \left( u \partial_{x} u + \tfrac12 \zeta \partial_{x} \zeta \right)(s,\cdot) ds.
\end{align*}
and
\begin{align*}
u(t,\cdot) = &-\sin \left( \frac{t}{\sqrt{\mu}} \psi(\sqrt{\mu} D) \right) \sqrt{\frac{1-b \mu \partial^2_{x}}{1 - d \mu \partial^2_{x}}} \zeta_{0} + \cos \left( \frac{t}{\sqrt{\mu}} \psi(\sqrt{\mu} D) \right)  u_{0}\\
&- \epsilon \int_{0}^{t} \sin \left( \frac{\tau-t}{\sqrt{\mu}} \psi(\sqrt{\mu} D)  \right) (1 - b \mu \partial_{x}^{2})^{-\frac12}(1 - d \mu \partial_{x}^{2})^{-\frac12} \left( u \partial_{x} \zeta + \tfrac12 \zeta \partial_{x} u \right)(s,\cdot) ds\\
&- \epsilon \int_{0}^{t} \cos \left( \frac{\tau-t}{\sqrt{\mu}} \psi(\sqrt{\mu} D)  \right)  (1-d \mu \partial_{x}^{2})^{-1} \left( u \partial_{x} u + \tfrac12 \zeta \partial_{x} \zeta \right)(s,\cdot) ds.
\end{align*}
The proof of Theorem \ref{thm:wellposedness_sys1dabcd} follows from the strategy given in Section \ref{sec:gen_disp_eq} using Corollary \ref{cor:boundedness_gen_abcd1d} together Lemma \ref{lem:besselprop}, Proposition \ref{prop:leibniz_J} and the energy estimates \eqref{eq:estim_energy_abcd_1d}.

\section{The Boussinesq systems \eqref{eq:abcd} when $n=2$}\label{sec:bous2d}

In this section we provide proofs of Theorem \ref{thm:wellposedness_sys2d_uniform_mu}, Theorem \ref{thm:wellposedness_sys2d_5/6} and Theorem \ref{thm:wellposedness_sys2d_1}. We define the norm $\| \; \|_{X^{s}_{\mu}}$ through 
\[
     \| (\zeta,\bfu) \|_{X^{s}_{\mu}}^{2} = \int_{\R^{2}}  \left| J^s \zeta \right|^2 + \mu b \left| J^s \nabla \zeta \right|^2 + \int_{\R}  \left| J^s \bfu \right|^2 + \mu d \left| J^s \nabla \cdot \bfu \right|^2
\]
and the associated functional space
\[
X^{s}_{\mu}(\R^{2}) = \left\{ (\zeta,\bfu) \in H^{s}(\R^{2})^{3} : \| (\zeta,\bfu) \|_{X^{s}_{\mu}} < \infty \right\}.
\] We proved in Proposition \ref{prop:existence_abcd} that there exists $T_{0}>0$ that only depends on $M$ and a unique maximal solution $(\zeta, u) \in \mathcal{C}([0,\tfrac{T_{0}}{\epsilon}];X^{s}_{\mu}(\R^{2}))$ of \eqref{eq:abcd}. Furthermore there exists a constant $C$ that only depends on $M$ and $s$ such that for any $t \in [0,\tfrac{T_{0}}{\epsilon}]$ we have
\begin{equation}\label{eq:estim_energy_abcd_2d}
\| (\zeta,\bfu)(t,\cdot) \|_{X^{s}_{\mu}} \leq \| (\zeta_{0},\bfu_{0})(t,\cdot) \|_{X^{s}_{\mu}} \exp \left( C \epsilon \int_{0}^{t} \left\| (\nabla \zeta, \nabla \nabla \frac{\nabla}{\Delta} \cdot \bfu)(s,\cdot) \right\|_{L^{\infty}} ds \right).
\end{equation}
Define $\bfU := (\zeta, \nabla \cdot \bfu)^{T}$ and $\bfU_{0} := (\zeta_{0}, \nabla \cdot \bfu_{0})^{T}$. Then from Duhamel's principle we get that
\[
\bfU(t) = e^{-t A(D)} \begin{pmatrix} \zeta_{0} \\ \bfu_{0} \end{pmatrix} + \epsilon \int_{0}^{t} e^{( \tau-t) A(D)} F(\tau) d\tau
\]
where 
\[
A(D) = \begin{pmatrix} 0 & \frac{1 + a \mu \Delta}{1-b \mu \Delta} \\ \frac{1 + a \mu \Delta}{1-d \mu \Delta} \Delta & 0 \end{pmatrix}  \text{   ,   } e^{tA(D)} = \begin{pmatrix} \cos \left( \frac{t}{\sqrt{\mu}} \psi(\sqrt{\mu} |D|) \right) & \frac{1}{|D|} \sqrt{\frac{1 - d \mu \Delta}{1-b \mu \Delta}} \sin \left( \frac{t}{\sqrt{\mu}} \psi(\sqrt{\mu} |D|) \right) \\ |D| \sqrt{\frac{1 - b \mu \Delta}{1-d \mu \Delta}}  \sin \left( \frac{t}{\sqrt{\mu}} \psi(\sqrt{\mu} |D|) \right) & \cos \left(\frac{t}{\sqrt{\mu}} \psi(\sqrt{\mu} |D|)\right) \end{pmatrix}
\]
and
\[
F = - \begin{pmatrix} (1-b \mu \Delta)^{-1} \left( \bfu \cdot \nabla \zeta + \tfrac12 \zeta \nabla \cdot \bfu \right) \\ (1-d \mu \Delta)^{-1} \nabla \cdot \left( (\bfu \cdot \nabla) \bfu + \tfrac12 \zeta \nabla \zeta \right). \end{pmatrix}
\]
Therefore
\begin{align*}
\zeta(t,\cdot) = &\cos \left( \frac{t}{\sqrt{\mu}} \psi(\sqrt{\mu} |D|) \right) \zeta_{0} + \sin \left( \frac{t}{\sqrt{\mu}} \psi(\sqrt{\mu} |D|) \right) \sqrt{\frac{1 - d \mu \Delta}{1-b \mu \Delta}} \sin \left( \frac{t}{\sqrt{\mu}} \psi(\sqrt{\mu} |D|) \right) \mathbf{R} \cdot \bfu_{0}\\
&- \epsilon \int_{0}^{t} \cos \left( \frac{\tau-t}{\sqrt{\mu}} \psi(\sqrt{\mu} |D|)  \right) (1-b \mu \Delta)^{-1} \left( \bfu \cdot \nabla \zeta + \tfrac12 \zeta \nabla \cdot \bfu \right)(s,\cdot) ds\\
&- \epsilon \int_{0}^{t} \sin \left( \frac{\tau-t}{\sqrt{\mu}} \psi(\sqrt{\mu} |D|)  \right) (1-d \mu \Delta)^{-\frac12} (1-b \mu \Delta)^{-\frac12} \mathbf{R} \cdot \left( (\bfu \cdot \nabla) \bfu + \tfrac12 \zeta \nabla \zeta \right)(s,\cdot) ds.
\end{align*}
and
\begin{align*}
\nabla \cdot \bfu(t,\cdot) = &-\sin \left( \frac{t}{\sqrt{\mu}} \psi(\sqrt{\mu} |D|) \right) \sqrt{\frac{1 - b \mu \Delta}{1-d \mu \Delta}} |D| \zeta_{0} + \cos \left( \frac{t}{\sqrt{\mu}} \psi(\sqrt{\mu} |D|) \right)  \nabla \cdot \bfu_{0}\\
&- \epsilon \int_{0}^{t} \sin \left( \frac{\tau-t}{\sqrt{\mu}} \psi(\sqrt{\mu} |D|)  \right) (1-d \mu \Delta)^{-\frac12} (1-b \mu \Delta)^{-\frac12} |D| \left( \bfu \cdot \nabla \zeta + \tfrac12 \zeta \nabla \cdot \bfu \right)(s,\cdot) ds\\
&- \epsilon \int_{0}^{t} \cos \left( \frac{\tau-t}{\sqrt{\mu}} \psi(\sqrt{\mu} |D|)  \right)  (1-d \mu \Delta)^{-1} \nabla \cdot \left( (\bfu \cdot \nabla) \bfu + \tfrac12 \zeta \nabla \zeta \right)(s,\cdot)(s,\cdot) ds.
\end{align*}
The proof of Theorem \ref{thm:wellposedness_sys2d_uniform_mu} and Theorem \ref{thm:wellposedness_sys2d_5/6} follow from the strategy given in Section \ref{sec:gen_disp_eq} using Corollary \ref{cor:boundedness_gen_abcd2d_p_neq_1} together Lemma \ref{lem:besselprop}, Proposition \ref{prop:leibniz_J}, energy estimates \eqref{eq:estim_energy_abcd_2d} and the fact that we actually have $\Delta \bf u = \nabla \nabla \cdot \bfu$ (since $\nabla^{\perp} \cdot \bfu = 0$).

Concerning the proof of Theorem \ref{thm:wellposedness_sys2d_1} we use instead Corollary \ref{cor:boundedness_gen_abcd2d_p_equal_1} and the following lemma.

\begin{lem}
Let $\delta \in (0,\tfrac12]$ and $T_{0}>0$. Then for any $T \in (0 , \min(T_{0},1)(- \delta \log(\delta))^{-1}]$ we have 
\[
\delta T \log \left(1 + \frac{T}{\delta^{2}} \right) \leq 2 T_{0}.
\]
\end{lem}

\section{The two dimensional classical Boussinesq system}\label{sec:proof_2d_classical_Boussinesq}

\subsection{Preliminaries}
In this part we prove Theorem \ref{thm:wellposedness_classical_Boussinesq_2d}. We recall the classical Boussinesq system \eqref{eq:classical_Boussinesq}
\[
    \left\lbrace
    \begin{array}{l}
     \zeta_t + \nabla \cdot {\bf u} + \nabla \cdot ((1+\epsilon \zeta) {\bf u}) = 0,\\
    (1-d \mu \nabla \nabla \cdot) {\bf u}_t + \nabla \zeta + \epsilon ({\bf u} \cdot \nabla) {\bf u} = 0
    \end{array}\right.
\]
In this context the norm $\| \; \|_{X^{s}_{\mu}}$ is defined through 
\[
     \| (\zeta,\bfu) \|_{X^{s}_{\mu}}^{2} = \int_{\R^{n}}  \left| J^s \zeta \right|^2 + \int_{\R^{n}}  \left| J^s \bfu \right|^2 + \mu d \left| J^s \nabla \cdot \bfu \right|^2
\]
and we recall the associated functional space
\[
X^{s}_{\mu}(\R^{n}) = \left\{ (\zeta,\bfu) \in H^{s}(\R^{n})^{n+1} : \| (\zeta,\bfu) \|_{X^{s}_{\mu}} < \infty \right\}.
\]
We have a local wellposedness result and blow-up criterion that can for instance be adapted from \cite[Proposition 2.7]{melinand2018} (see also \cite{Saut2012,Saut2017}).

\begin{prop}\label{prop:local_wellposedness_classical_Boussinesq_2d}
    Let $n=2$ and $d>0$. Let $\epsilon,\mu \in (0,1]$. Let $M>0$, $h_{\min}>0$ and $s > 2$. Assume that $(\zeta_0,\bfu_0) \in X^{s}_\mu(\R)$ with $\| (\zeta_{0},\bfu_{0}) \|_{X^{s}_{\mu}} \leq M$ and that $1+\epsilon \zeta_{0} \geq h_{\min}$. Then there exists a constant $T_{0}>0$ that only depends on $M$ and $s$ such that \eqref{eq:classical_Boussinesq} admits a unique solution 
\[
        (\zeta,\bfu) \in C([0,\tfrac{T_{0}}{\epsilon}];X_\mu^s(\R^{2}))
\]
    satisfying the initial conditions $\zeta(0) = \zeta_0$ and $\bfu(0) = \bfu_0$. Moreover,
\[
        \sup_{t\in[0,\tfrac{T_{0}}{\epsilon}]} \norm{(\zeta,\bfu)(t)}_{X_\mu^s} \lesssim \norm{(\zeta_0,\bfu_0)}_{X_\mu^s} \text{   and  } \inf_{t\in[0,\tfrac{T_{0}}{\epsilon}]} (1+\epsilon \zeta(t,\cdot)) \geq \frac{h_{\min}}{2}.
\]
Finally, if we denote by $T^\ast$ the maximal existence time of the solution and assume that $T^\ast < \infty$ then, either 
\[
     \limsup_{t\nearrow T^\ast} \norm{(\zeta,\bfu)(t)}_{X_\mu^s} = \infty \text{   or   } \liminf_{t\nearrow T^\ast} (1+\epsilon \zeta(t,\cdot)) = 0.
\]
\end{prop}

\begin{proof}
The main idea is to define the energy 
\[
\mathcal{E}^{s}(\zeta,\bfu) = \frac12 \int_{\R^{2}} |J^{s} \zeta|^{2} + \frac12 \int_{\R^{2}} (1+\epsilon \zeta) |J^{s}\bfu|^{2} + (1+\epsilon \zeta) |\nabla \cdot \bfu|^{2}
\]
and notice that 
\[
\frac{d}{dt} \mathcal{E}^{s}(\zeta,\bfu)  \leq \epsilon f(\| (\zeta,\bfu) \|_{X^{s}_{\mu}}) \mathcal{E}^{s}(\zeta,\bfu)
\]
for some nondecreasing positive function $f$. Then we remark that $\sqrt{\mathcal{E}^{s}}$ is an equivalent norm to $\| \; \|_{X^{s}_{\mu}}$ when $\zeta \in L^{\infty}(\R^{2})$ and $\inf (1+\epsilon \zeta) > 0$.
\end{proof}

Then we provide a useful lemma to control our change of unknown. 

\begin{lem}\label{lem:technical_change_unknowns}
Let $n=2$ and $s>1$. Let $M,h_{\min}>0$. Let $\epsilon \in (0,1]$.
\begin{enumerate}
\item Let $\zeta \in H^{s}(\R^{2})$ with $\| \zeta \|_{H^{s}} \leq M$ and $1+\epsilon \zeta \geq h_{\min}$. Define $\tilde \zeta = \frac{2}{\epsilon} \left( \sqrt{1+\epsilon \zeta} - 1 \right)$. Then  $\tilde \zeta \in H^{s}(\R^{2})$ and there exists a constant $C_{M}>0$ that only depends on $M$, $h_{\min}$ and $s$ such that
\[
\| \tilde \zeta \|_{H^{s}} \leq C_{M} \| \zeta \|_{H^{s}}.
\]
\item Let $\tilde \zeta \in H^{s}(\R^{2})$ with $\| \tilde \zeta \|_{H^{s}} \leq M$ and $1 + \frac{\epsilon}{2} \zeta \geq h_{\min}$. Define $\zeta = \frac{1}{\epsilon} \left( \left( 1+ \frac{\epsilon}{2} \tilde \zeta \right)^{2} - 1 \right)$. Then  $\zeta \in H^{s}(\R^{2})$ and there exists a constant $C_{M}>0$ that only depends on $M$, $h_{\min}$ and $s$ such that
\[
\| \zeta \|_{H^{s}} \leq C_{M} \| \tilde \zeta \|_{H^{s}}.
\]
\end{enumerate}
\end{lem}

\begin{proof}
The proof follows from a Moser type nonlinear estimate, see for instance \cite[Proposition 2.2]{Alinhac_gerard} with $F(y)=\sqrt{1+y} - 1$ for (1) and $F(y)=(1+y)^2 - 1$ for (2), together with Sobolev embedding theorem.
\end{proof}

\subsection{Proof of Theorem \ref{thm:wellposedness_classical_Boussinesq_2d}}

Let $(\zeta_0,\bfu_0) \in X^{s}_\mu(\R)$ be such that $\| (\zeta_{0},\bfu_{0}) \|_{X^{s}_{\mu}} \leq M$, $\nabla^{\perp} \cdot \bfu_{0} = 0$ and $1+\epsilon \zeta_{0} \geq h_{\min}$. Define
\[
\tilde \zeta_{0} = \frac{2}{\epsilon} \left( \sqrt{1+\epsilon \zeta_{0}} - 1 \right) \text{   and   } {\bf \tilde u}_{0} = {\bf u}_{0}.
\]
By Lemma \ref{lem:technical_change_unknowns}-(2), $(\tilde \zeta_{0},{\bf \tilde u}_{0}) \in X^{s}_{\mu}(\R^{2})$ and there exists a constant $C_{1}>0$ that only depends on $M$ and $s$ such that
\[
\| (\tilde \zeta_{0} , {\bf \tilde u}_{0}) \|_{X^{s}_{\mu}} \leq C_{1}.
\] 
Theorem \ref{thm:wellposedness_sys2d_uniform_mu} and Theorem \ref{thm:wellposedness_sys2d_1} provide then a solution $(\tilde \zeta, {\bf \tilde u}) \in \mathcal{C}([0,T_{\epsilon,\mu}],X^{s}_{\mu}(\R^{2}))$ of System \eqref{eq:abcd} (with $a=b=0$ and $d>0$) with initial datum $(\tilde \zeta_{0} , {\bf \tilde u}_{0})$ where 
    \[
         T_{\epsilon,\mu}= \frac{c}{\epsilon} \max \left( \frac{1}{\epsilon^{\frac13}} ,  \frac{\sqrt{\mu}}{\epsilon \log \left( \frac{\sqrt{\mu}}{\epsilon^2} \right)} \right)
    \]
for some $c>0$ that only depends on $C_{1}$ and $s$. Since $1+\frac{\epsilon}{2} \tilde \zeta_{0} \geq \sqrt{h_{\min}}$, by reducing $c$ if necessary we can assume that, for any $t \in [0,T_{\epsilon,\mu}]$, $1+ \frac{\epsilon}{2} \tilde \zeta(t,\cdot) \geq \sqrt{\frac{h_{\min}}{2}}$. We then define
\[
\zeta = \frac{1}{\epsilon} \left( \left( 1+ \frac{\epsilon}{2} \tilde \zeta \right)^{2} - 1 \right) \text{   and   } {\bf u} = {\bf \tilde u}
\]
and note that $(\zeta,\bfu)$ is a solution of System \eqref{eq:classical_Boussinesq} with initial datum $(\zeta_{0},\bfu_{0})$. By Lemma \ref{lem:technical_change_unknowns}-(1), $(\zeta, \bfu) \in \mathcal{C}([0,T_{\epsilon,\mu}],X^{s}_{\mu}(\R^{2}))$ and the result follows by local uniqueness obtained in Proposition \ref{prop:local_wellposedness_classical_Boussinesq_2d}.

\section*{Acknowledgements}
\noindent
NST was supported by the VISTA program, the Norwegian Academy of Science and Letters, and Equinor. Research of B.M was partially supported by the ANR Project HEAD ANR-24-CE40-3260.

\section*{AI use} During the preparation of this work, BM experimented with Lumo AI as a proofreading tool. The experiment identified only a small number of minor typographical errors, which the authors corrected. No AI tool was used in developing the proofs or writing the text.

\appendix
\section{About a new class of fully symmetric {\it abcd} Boussinesq systems}\label{sec:derivationFSabcd}

\subsection{Derivation}
We recall the so called {\it abcd} Boussinesq systems firstly derived in \cite{Bona2002} (see also \cite[Chapter 5]{Lannes2013})
\begin{equation}
    \label{eq:abcd_standard}
    \left\lbrace
    \begin{array}{l}
    (1-b \mu \Delta) \zeta_t + \nabla \cdot {\bf u} + a \mu \Delta \nabla \cdot {\bf u} + \nabla \cdot \left( (1+\epsilon \zeta) \bfu \right) = 0,\\
    (1-d \mu \nabla \nabla \cdot) {\bf u}_t + \nabla \zeta + c \mu \nabla \Delta \zeta + \epsilon ({\bf u} \cdot \nabla) {\bf u} = 0
    \end{array}\right.
    \end{equation}
where $a \leq 0$ and $b,d \geq 0$. Note that this asymptotic model is derived in the regime $\mathcal{R}_{\mathrm{LW}} := \left\{ (\epsilon,\mu) \in (0,1]^2 : \epsilon \lesssim \mu \right\}$ and is a $\mathcal{O}(\mu^{2})$ approximation of the water waves equations.

\begin{remark}
When $n=2$ an alternative version of the {\it abcd} Boussinesq systems can be found in the literature
\[
    \left\lbrace
    \begin{array}{l}
    (1-b \mu \Delta) \zeta_t + \nabla \cdot {\bf u} + a \mu \Delta \nabla \cdot {\bf u} + \nabla \cdot \left( (1+\epsilon \zeta) \bfu \right) = 0,\\
    (1-d \mu \Delta) {\bf u}_t + \nabla \zeta + c \mu \nabla \Delta \zeta + \epsilon ({\bf u} \cdot \nabla) {\bf u} = 0.
    \end{array}\right.
\]
We emphasize that this last system is only valid in the context of irotational flows. When vorticity is taken into account then one must consider \eqref{eq:abcd_standard} (see for instance \cite{melinand2017,melinand2018} in the case $a=b=c=0$ and $d=\tfrac13$). 
\end{remark}
Influence by the work of Sideris on his study of a large existence time for the compressible Euler equations (see for instance \cite{sideris1997}) we define
\[
\tilde \zeta = \frac{2}{\epsilon} \left( \sqrt{1+\epsilon \zeta} - 1 \right) \text{   and   } {\bf \tilde u} = {\bf u}
\]
and notice that $(\tilde \zeta, {\bf \tilde u})$ satisfies
 \begin{equation*}
    \left\lbrace
    \begin{array}{l}
    (1-b \mu \Delta) \tilde \zeta_t + \nabla \cdot {\bf \tilde u} + a \mu \Delta \nabla \cdot {\bf \tilde u} + \epsilon {\bf \tilde u} \cdot \nabla \tilde \zeta + \frac{\epsilon}{2} \tilde \zeta \nabla \cdot {\bf \tilde u} = \mathcal{O}(\mu^{2}),\\
    (1-d \mu \nabla \nabla \cdot) {\bf \tilde u}_t + \nabla \tilde \zeta + c \mu \nabla \Delta \tilde \zeta + \epsilon ({\bf \tilde u} \cdot \nabla) {\bf \tilde u} + \frac{\epsilon}{2} \tilde \zeta \nabla \tilde \zeta = \mathcal{O}(\mu^{2}).
    \end{array}\right.
    \end{equation*}
    Thus by transitivity the asymptotic model
     \begin{equation*}
    \left\lbrace
    \begin{array}{l}
    (1-b \mu \Delta) \tilde \zeta_t + \nabla \cdot {\bf \tilde u} + a \mu \Delta \nabla \cdot {\bf \tilde u} + \epsilon {\bf \tilde u} \cdot \nabla \tilde \zeta + \frac{\epsilon}{2} \tilde \zeta \nabla \cdot {\bf \tilde u} = 0,\\
    (1-d \mu \nabla \nabla \cdot) {\bf \tilde u}_t + \nabla \tilde \zeta + c \mu \nabla \Delta \tilde \zeta + \epsilon ({\bf \tilde u} \cdot \nabla) {\bf \tilde u} + \frac{\epsilon}{2} \tilde \zeta \nabla \tilde \zeta = 0,
    \end{array}\right.
    \end{equation*}
is a $\mathcal{O}(\mu^{2})$ approximation of the water waves equations in the regime $\mathcal{R}_{\mathrm{LW}} := \left\{ (\epsilon,\mu) \in (0,1]^2 : \epsilon \lesssim \mu \right\}$.

\begin{remark}\label{remark:classical_Boussinesq_change_unknowns}
In the case $a=b=0$, $(\tilde \zeta, {\bf \tilde u})$ exactly satisfies
 \begin{equation*}
    \left\lbrace
    \begin{array}{l}
    \tilde \zeta_t + \nabla \cdot {\bf \tilde u} + \epsilon {\bf \tilde u} \cdot \nabla \tilde \zeta + \frac{\epsilon}{2} \tilde \zeta \nabla \cdot {\bf \tilde u} = 0,\\
    (1-d \mu \nabla \nabla \cdot) {\bf \tilde u}_t + \nabla \tilde \zeta + \epsilon ({\bf \tilde u} \cdot \nabla) {\bf \tilde u} + \frac{\epsilon}{2} \tilde \zeta \nabla \tilde \zeta = 0.
    \end{array}\right.
    \end{equation*}
\end{remark}

\subsection{Long time existence}

We recall our system (note that we take $a=c$)
 \begin{equation*}
    \left\lbrace
    \begin{array}{l}
    (1-b \mu \Delta)  \zeta_t + \nabla \cdot {\bf  u} + a \mu \Delta \nabla \cdot {\bf  u} + \epsilon {\bf  u} \cdot \nabla  \zeta + \frac{\epsilon}{2}  \zeta \nabla \cdot {\bf  u} = 0,\\
    (1-d \mu \nabla \nabla \cdot) {\bf  u}_t + \nabla  \zeta + a \mu \nabla \Delta  \zeta + \epsilon ({\bf  u} \cdot \nabla) {\bf  u} + \frac{\epsilon}{2}  \zeta \nabla  \zeta = 0.
    \end{array}\right.
    \end{equation*}

Since the linear and nonlinear parts are symmetric, one can easily obtain a long time existence. Let $s \geq 0$. We define the norm $\| \; \|_{X^{s}_{\mu}}$ through 
\[
     \| (\zeta,\bfu) \|_{X^{s}_{\mu}}^{2} = \int_{\R^{n}}  \left| J^s \zeta \right|^2 + \mu b \left| J^s \nabla \zeta \right|^2 + \int_{\R^{n}}  \left| J^s \bfu \right|^2 + \mu d \left| J^s \nabla \cdot \bfu \right|^2
\]
and the associated functional space
\[
X^{s}_{\mu}(\R^{n}) = \left\{ (\zeta,\bfu) \in H^{s}(\R^{n})^{n+1} : \| (\zeta,\bfu) \|_{X^{s}_{\mu}} < \infty \right\}.
\]

\begin{prop}\label{prop:existence_abcd}
Let $n =1$ or $2$, $\epsilon, \mu \in (0,1]$, $M>0$, $s > \tfrac{d}{2} + 1$ and $(\zeta_{0},\bfu_{0}) \in X_{s}(\R^{n})$ with 
\[
\| (\zeta_{0},\bfu_{0}) \|_{X^{s}_{\mu}} \leq M.
\]
There exists $T_{0}>0$ that only depends on $M$ and a unique maximal solution $(\zeta, \bfu) \in \mathcal{C}([0,\tfrac{T_{0}}{\epsilon}];X^{s}_{\mu}(\R^{n}))$. Furthermore, there exists a constant $C$ that only depends on $M$ and $s$ such that for any $t \in [0,\tfrac{T_{0}}{\epsilon}]$ we have
\[
\| (\zeta,\bfu)(t,\cdot) \|_{X^{s}_{\mu}} \leq \| (\zeta_{0},\bfu_{0})(t,\cdot) \|_{X^{s}_{\mu}} \exp \left( C \epsilon \int_{0}^{t} \| (\nabla \zeta, \nabla \bfu)(s,\cdot) \|_{L^{\infty}} ds \right).
\]
Moreover when $n=2$, if $\nabla^{\perp} \cdot \bfu_{0} = 0$ then there exists a constant $C$ that only depends on $M$ such that for any $t \in [0,\tfrac{T_{0}}{\epsilon}]$ we have $\nabla^{\perp} \cdot \bfu(t,\cdot) = 0$ and
\[
\| (\zeta,\bfu)(t,\cdot) \|_{X^{s}_{\mu}} \leq \| (\zeta_{0},\bfu_{0})(t,\cdot) \|_{X^{s}_{\mu}} \exp \left( C \epsilon \int_{0}^{t} \left\| (\nabla \zeta, \nabla \nabla \frac{\nabla}{\Delta} \cdot \bfu)(s,\cdot) \right\|_{L^{\infty}} ds \right).
\]
\end{prop}

\begin{proof}

Since the nonlinear part is symmetric the existence follows from a classical compactness argument through a regularization process. We only provide a priori energy estimates. We note that
 \begin{equation*}
    \left\lbrace
    \begin{array}{l}
    (1-b \mu \Delta)  J^{s} \zeta_t + \nabla \cdot J^{s} \bfu + a \mu \Delta \nabla \cdot J^{s} \bfu + \epsilon \bfu \cdot \nabla J^{s} \zeta + \frac{\epsilon}{2}  \zeta \nabla \cdot J^{s} \bfu = \epsilon R_{1},\\
    (1-d \mu \nabla \nabla \cdot) J^{s} \bfu_t + \nabla  \zeta + a \mu \nabla \Delta J^{s} \zeta + \epsilon (\bfu \cdot \nabla) J^{s} \bfu + \frac{\epsilon}{2}  \zeta \nabla J^{s} \zeta = \epsilon {\bf R}_{2}
    \end{array}\right.
    \end{equation*}
    where
\[
R_{1} = - [J^{s} ,\bfu ] \nabla \zeta - \tfrac12 [J^{s},\zeta] \nabla \cdot \bfu   \text{   and   } {\bf R}_{2} = - ([J^{s} , (\bfu \cdot \nabla)] \bfu - \tfrac12 [J^{s},\zeta] \nabla \zeta.
\]
    Then we take the inner product of the previous system with $(J^{s} \zeta, J^{s} \bfu)^{T}$, integrate in space, integrate by parts and use Kato-Ponce commutator estimate \eqref{eq:kato_ponce} in order to get
\[
\tfrac12 \frac{d}{dt} \| (\zeta,\bfu)(t,\cdot) \|_{X^{s}_{\mu}}^{2} \lesssim \epsilon \| (\nabla \zeta,\nabla \bfu) \|_{L^{\infty}} \| (\zeta,\bfu)(t,\cdot) \|_{H^{s}}^{2} 
\]    
and the bound follows from Grönwall’s inequality and the fact that the $H^{s}$-norm of $(\zeta,\bfu)$ is controlled by the $X^{s}_{\mu}$-norm. Then in the case $\nabla^{\perp} \cdot \bfu_{0} = 0$ we note that $\nabla^{\perp} \cdot \bfu$ satisfies the equation
\[
\partial_{t} \nabla^{\perp} \cdot \bfu + \epsilon (\bfu \cdot \nabla) \nabla^{\perp} \cdot \bfu + \epsilon (\nabla \cdot \bfu) \nabla^{\perp} \cdot \bfu = 0
\]
so that for any $t \in [0,\tfrac{T_{0}}{\epsilon}]$ we have $\nabla^{\perp} \cdot \bfu(t,\cdot) = 0$. Therefore from an Hodge-Weyl decomposition 
\[
\bfu(t,\cdot) = \nabla \frac{\nabla}{\Delta} \cdot \bfu(t,\cdot) + \nabla^{\perp} \frac{\nabla^{\perp}}{\Delta} \cdot \bfu(t,\cdot) = \nabla \frac{\nabla}{\Delta} \cdot \bfu(t,\cdot)
\]
and the second bound follows.
\end{proof}

\section{Dispersive estimates}\label{sec:disp_estim}

\subsection{General setting}

We gather here dispersive estimates stated in \cite{Melinand2024} and some improvements. We recall that $n=1$ or $2$. Consider a phase $\psi$ that satisfies \eqref{psi_assumpt}. Let $\gamma \in \N^{n}$. Our goal is to provide an estimate of the type
\[
\left\| \mathrm{e}^{-\frac{it}{\sqrt{\mu}} \psi(\sqrt{\mu} |D|)} \frac{\partial^{\gamma}}{|D|^{|\gamma|}} f \right\|_{L^{\infty}_{x}(\R^{n})} \lesssim \frac{\mu^{\theta}}{|t|^{\frac1p}} \| J^{-s} f \|_{L^{1}(\R^{n})}
\]
for some appropriate $s \in \R$, $p \geq \frac{2}{d}$ and $\theta \in \R$. To do so we split the low, intermediate and high frequencies using an homogeneous Littlewood-Paley decomposition. Fix $\chi \in C^\infty_c((-2,2))$ be such that $\chi(s) = 1$ on $|s| \leq 1$. We define $P(s) := \chi (s) - \chi(2s)$. We are reduced to estimate, for some subset $J$ of $\Z$,
\[
\left\| \sum_{k \in J} \mathrm{e}^{-\frac{it}{\sqrt{\mu}} \psi(\sqrt{\mu} D)} \frac{\partial^{\gamma}}{|D|^{|\gamma|}} P(\tfrac{\sqrt{\mu} D}{2^{k}}) f \right\|_{L^{\infty}_{x}} \leq \left\| \mathcal{F}^{-1} \left( \sum_{k \in J} \mathrm{e}^{-\frac{it}{\sqrt{\mu}} \psi(\sqrt{\mu} D)} \frac{\partial^{\gamma}}{|D|^{|\gamma|}} P(\tfrac{\sqrt{\mu} D}{2^{k}}) |D|^{s} \right) \right\|_{L^{\infty}_{x}} \| |D|^{-s} f \|_{L^{1}}
\]
where we use Young's convolution inequality. Then in the following we need that
\[
\mathcal{F}^{-1} \left( \sum_{k \in J} \mathrm{e}^{-\frac{it}{\sqrt{\mu}} \psi(\sqrt{\mu} D)} \frac{\partial^{\gamma}}{|D|^{|\gamma|}} P(\tfrac{\sqrt{\mu} D}{2^{k}}) |D|^{s} \right) = \sum_{k \in J} \mathcal{F}^{-1} \left( \mathrm{e}^{-\frac{it}{\sqrt{\mu}} \psi(\sqrt{\mu} D)} \frac{\partial^{\gamma}}{|D|^{|\gamma|}} P(\tfrac{\sqrt{\mu} D}{2^{k}}) |D|^{s} \right).
\]
Let us explain why it is true in our context. Let $y_{0}>0$ and consider the case $J=(0,y_{0})$. We notice that when $s > -d$ there is no issue by Fubini's theorem. We claim that it is also true when $d\frac{\beta}{2} \leq s < -d$. Indeed if $x \in \R$, $\mu>0$ and $t \in \R^{\ast}$ we have
\[
\lim_{N \to \infty} \int_{\R^{n}} e^{i x \xi} e^{ \frac{t}{\sqrt{\mu}} \psi(\sqrt{\mu} \xi)} \chi \left( \frac{2^{N} |\xi|}{\sqrt{\mu}} \right) \frac{i^{|\gamma|} \xi^{\gamma}}{|\xi|^{|\gamma|}} |\xi|^{s} d\xi = 0
\]
which justifies the interchanging\footnote{The limit can be obtained after using polar coordinates when $n=2$, integrating by parts and using Lebesgue's dominated convergence theorem.}. In the case $J=(y_{0},\infty)$ the interchanging is true if $s<-d$ or if $-d < s \leq d \frac{\alpha}{2}$ by the same kind of arguments. 

\subsection{$n=1$} 

It is convenient to introduce for any $t \in \R$, $x \in \R$, $s \in \R$ and $k \in \mathbb{Z}$ the quantity $I^{s}_{t,x,k}$ defined through
\[
I^{s}_{t,x,k} := \int_{\R^{+}} e^{i x \xi} e^{i \tfrac{t}{\sqrt{\mu}} \psi(\sqrt{\mu} r)} P(\tfrac{\sqrt{\mu} r}{2^{k}}) r^{s} dr.
\]

We provide  low frequency and high frequency bounds that correspond to \cite[Lemma 2.5]{Melinand2024} and \cite[Lemma 2.6]{Melinand2024}.

\begin{lem}\label{lem:disp1dlowfreq}
Let $\Lambda,\lambda,y_{0}>0$, $l \in \R^{\ast}$, $s \in \R$ and $\beta \in \R \backslash \{ - 2 \}$. Assume that $\psi$ is a $\mathcal{C}^{2}$ odd function with $|\psi''(y)| \geq \lambda y^{\beta}$ for any $y \in (0,y_{0}]$. 
\begin{enumerate}
\item There exists $C>0$ such that for any $t \in \R^{\ast}$, any $\mu>0$ and any $k \in \Z$ be such that $2^{k} \leq \frac{y_{0}}{2}$, we have
\[
\left| I^{s}_{t,x,k} \right| \leq C \frac{\mu^{\frac{1-sp-p}{2p}} 2^{(s+\frac{p-2-\beta}{p}) k}}{|t|^{\frac1p}}.
\]
\item If $\frac{\beta}{2}>s>-1$ or $\frac{\beta}{2}<s<-1$ there exists $C>0$ such that for any $t \in \R^{\ast}$ and any $\mu>0$,
\[
\sum_{2^{k} \leq \frac{y_{0}}{2}} \sup_{x \in \R^2} \left| I^{s}_{t,x,k} \right|  \leq C  \frac{\mu^{-\frac{(\beta+1)(s+1)}{2(\beta+2)}}}{|t|^{\frac{s+1}{\beta+2}}}.
\]
\item Furthermore if $\lambda y^{\beta+1} \leq |\psi'(y)-l| \leq \Lambda y^{\beta+1}$ for any $y \in (0,y_{0}]$, there exists $C>0$ such that for any $t \in \R^{\ast}$ and any $\mu>0$
\[
\sup_{x \in \R^2} \sum_{2^{k} \leq \frac{y_{0}}{2}}  \left| I^{\frac{\beta}{2}}_{t,x,k} \right|  \leq C  \frac{\mu^{-\frac{\beta+1}{4}}}{|t|^{\frac12}}.
\]
\end{enumerate}
\end{lem}

\begin{lem}\label{lem:disp1dhighfreq}
Let $\Lambda,\lambda,y_{1}>0$, $l \in \R^{\ast}$, $s \in \R$ and $\alpha \in \R \backslash \{ - 2 \}$. Assume that $\psi$ is a $\mathcal{C}^{2}$ odd function with $|\psi''(y)| \geq \lambda y^{\alpha}$ for any $y \in [y_{0},\infty)$. 
\begin{enumerate}
\item For any $p \geq 2$, There exists $C>0$ such that for any $t \in \R^{\ast}$, any $\mu>0$ and any $k \in \Z$ be such that $2^{k} \geq 2 y_{1}$, we have
\[
\left| I^{s}_{t,x,k} \right| \leq C \frac{\mu^{\frac{1-sp-p}{2p}} 2^{(s+\frac{p-2-\alpha}{p}) k}}{|t|^{\frac1p}}.
\]
\item If $\frac{\alpha}{2}>s>-1$ or $\frac{\alpha}{2}<s<-1$ there exists $C>0$ such that for any $t \in \R^{\ast}$ and any $\mu>0$
\[
\sum_{2^{k} \leq 2 y_{1}} \sup_{x \in \R^2} \left| I^{s}_{t,x,k} \right|  \leq C  \frac{\mu^{-\frac{(\alpha+1)(s+1)}{\alpha+2}}}{|t|^{\frac{s+1}{\alpha+2}}}.
\]
\item Furthermore if $\lambda y^{\alpha+1} \leq |\psi'(y)-l| \leq \Lambda y^{\alpha+1}$ for any $y \in [y_{0},\infty)$ and $\alpha \neq -1$, there exists $C>0$ such that for any $t \in \R^{\ast}$ and any $\mu>0$
\[
\sup_{x \in \R^2} \sum_{2^{k} \geq 2 y_{1}}  \left| I^{\frac{\alpha}{2}}_{t,x,k} \right|  \leq C  \frac{\mu^{-\frac{\alpha+1}{4}}}{|t|^{\frac12}}.
\]
\end{enumerate}
\end{lem}

Then we give an intermediate frequency bound that corresponds to \cite[Lemma 2.9]{Melinand2024}.

\begin{lem}\label{lem:disp1dintermedfreq}
Let $y_{0},y_{1} \in \R^{\ast}_{+}$ with $4y_{0} \leq y_{1}$. Let $s \in \R$, $\lambda> 0$ and $p \in \N$ with $p \geq 2$. Assume that $\psi$ is a $\mathcal{C}^{p}$ odd function with $\displaystyle \sum_{m=2}^{p} |\psi^{(m)}| \geq \lambda$ on $[y_{0},y_{1}]$. There exists $C>0$ such that for any $t \in \R^{\ast}$ and any $\mu>0$
\[
\sup_{x \in \R} \sum_{2 y_{0} \leq 2^{k} \leq \frac{y_{1}}{2}} \left| I^{s}_{t,x,k} \right| \leq C \frac{\mu^{\frac{1-sp-p}{2p}}}{|t|^{\frac{1}{p}}}.
\]
\end{lem}

\subsection{$n=2$} 
We note that for any $x \in \R^{2}$ we have
\[
\int_{\R^2} e^{i x \cdot \xi} e^{i \tfrac{t}{\sqrt{\mu}} \psi(\sqrt{\mu} |\xi|)} P(\tfrac{\sqrt{\mu} |\xi|}{2^{k}}) i^{|\gamma|} \frac{\xi^{\gamma}}{|\xi|^{|\gamma|}} |\xi|^{s} d\xi = \int_{\R^{+}} \int_{0}^{2\pi} e^{i r |x| \sin(\theta)} e^{i \tfrac{t}{\sqrt{\mu}} \psi (\sqrt{\mu} r)} P(\tfrac{\sqrt{\mu} r}{2^{k}}) u(\theta) r^{s+1} d\theta dr
\]
for some smooth $2\pi$-periodic function $u$. We introduce $J_{u}$ through: for any $\tau \in \R$
\[
J_{u}(\tau) := \int_{0}^{2\pi} e^{i \tau \sin(\theta)} u(\theta) d\theta.
\]
Then
\[
\int_{\R^2} e^{i x \cdot \xi} e^{i \tfrac{t}{\sqrt{\mu}} \psi(\sqrt{\mu} |\xi|)} P(\tfrac{\sqrt{\mu} |\xi|}{2^{k}}) i^{|\gamma|} \frac{\xi^{\gamma}}{|\xi|^{|\gamma|}} |\xi|^{s} d\xi = \int_{\R^{+}} e^{i \tfrac{t}{\sqrt{\mu}} \psi (\sqrt{\mu} r)} J_{u}(|x|r) P(\tfrac{\sqrt{\mu} r}{2^{k}}) r^{s+1} dr.
\]

Let us give some basic properties of the function $J_{u}$. A direct application of Van der Corput's Lemma gives
\begin{equation}\label{ineq:besselu1}
 |J_{u}(\tau)| + |J_{u}'(\tau)| \lesssim \frac{1}{\sqrt{1+|s|}}
\end{equation}
and introducing a smooth nonnegative $2\pi$-periodic function $\chi$ with $\chi(x)=0$ for $x\in [\frac{5\pi}{4}, \frac{7 \pi}{4}]$ and $\chi(x)=1$ for any $ x\in [\frac{\pi}{4}, \frac{3 \pi}{4}]$ with $\chi(x) = \chi(2\pi - x )$ for $x \in [0,\frac{\pi}{8}]$, one can decompose $J_{u}$ as
\begin{align*}
J_{u}(\tau) &= e^{i\tau} \int_{0}^{2\pi} \chi(\theta) e^{i\tau (\sin(\theta)-1)} u(\theta)  d\theta + e^{-i\tau} \int_{0}^{2\pi} (1-\chi(\theta)) e^{i\tau (\sin(\theta)+1)} u(\theta)  d\theta\\
&:= e^{i\tau} h_{u,-}(\tau) + e^{-i\tau} h_{u,+}(\tau).
\end{align*}
Integrating by parts and using Van der Corput's Lemma, one can get for any $p \in \N$
\begin{equation}\label{ineq:besselu2}
|h_{u,\pm}^{(p)}(\tau)| \lesssim \frac{1}{(1+|\tau|)^{p+\frac12}}.
\end{equation}
We can then adapt all the proofs of \cite[Section 2.4]{Melinand2024} using $J_{u}$ instead of the Bessel function $J_{0}$ since one has the bounds \eqref{ineq:besselu1} and \eqref{ineq:besselu2}.

It is convenient to introduce for any $t \in \R$, $x \in \R^{2}$, $s \in \R$ and $k \in \mathbb{Z}$ the quantity $I^{s}_{t,x,k}$ defined through
\[
I^{s}_{t,x,k} := \int_{\R^{+}} e^{i \tfrac{t}{\sqrt{\mu}} \psi(\sqrt{\mu} r)} J_{u}(|x|r) P(\tfrac{\sqrt{\mu} r}{2^{k}}) r^{s+1} dr.
\]

The first lemma gives low frequency bounds. 

\begin{lem}\label{lem:disp2dlowfreq}
Let $\Lambda,\lambda,y_{0}>0$, $l \in \R^{\ast}$, $s \in \R$ and $\beta \geq -1$. Assume that $\psi$ is a $\mathcal{C}^{2}$ odd function with $|\psi'(y)| \geq \lambda$ and that $|\psi''(y)| \geq \lambda y^{\beta}$ for any $y \in (0,y_{0}]$. 
\begin{enumerate}
\item There exists $C>0$ such that for any $t \in \R^{\ast}$, any $\mu>0$ and any $k \in \Z$ be such that $2^{k} \leq \frac{y_{0}}{2}$, we have
\[
\left| I^{s}_{t,x,k} \right| \leq C \frac{\mu^{-\frac{(s+1)}{2}} 2^{(s+\frac{1-\beta}{2}) k}}{|t|}.
\]
\item There exists $C>0$ such that for any $p \geq 2$, any $t \in \R^{\ast}$, any $\mu>0$ and any $k \in \Z$ be such that $2^{k} \leq \frac{y_{0}}{2}$, we have
\[
\left| I^{s}_{t,x,k} \right| \leq C \frac{\mu^{-\frac{(s+2-\frac1p)}{2}} 2^{(s+2-\frac1p) k}}{|t|^{\frac1p}}.
\]
\item If $s \in (-\frac32,\frac{\beta-1}{2})$, there exists $C>0$ such that for any $t \in \R^{\ast}$ and any $\mu>0$
\[
\sum_{2^{k} \leq \frac{y_{0}}{2}} \sup_{x \in \R^2} \left| I^{s}_{t,x,k} \right|  \leq C  \frac{\mu^{-\frac{(\beta+1)(2s+3)}{4(\beta+2)}}}{|t|^{\frac12 + \frac{2s+3}{2(\beta+2)}}}.
\]
\item Furthermore if $\lambda y^{\beta+1} \leq |\psi'(y)-l| \leq \Lambda y^{\beta+1}$ for any $y \in (0,y_{0}]$ and $\beta \neq -1$, there exists $C>0$ such that for any $t \in \R^{\ast}$ and any $\mu>0$
\[
\sup_{x \in \R^2} \sum_{2^{k} \leq \frac{y_{0}}{2}}  \left| I^{\frac{\beta-1}{2}}_{t,x,k} \right|  \leq C  \frac{\mu^{-\frac{\beta+1}{4}}}{|t|}.
\]
\end{enumerate}
\end{lem}

\begin{proof}
The first point is an adaptation of the proof of \cite[Lemma 2.14]{Melinand2024}. The second point is obtained in a similar way to \cite[Lemma 2.21-(1)]{Melinand2024}. Let us prove the third point. In that case $s+\frac32 > 0$ and $s+\frac{1-\beta}{2}<0$. Using the first and second point we note that for any $k \in \Z$ be such that $2^{k} \leq \frac{y_{0}}{2}$ we have
\[
|I^{s}_{t,x,k}| \lesssim \min \left( \frac{\mu^{-\frac{(s+\frac32)}{2}} 2^{(s+\frac32) k}}{\sqrt{|t|}},  \frac{\mu^{-\frac{(s+1)}{2}} 2^{(s+\frac{1-\beta}{2}) k}}{|t|} \right) 
\]
so that 
\[
\sum_{2^{k} \leq \frac{y_{0}}{2}} \left| I^{s}_{t,x,k} \right| \lesssim \sum_{2^{k} |t|^{\frac{1}{\beta+2}} \leq \mu^{\frac{1}{2(\beta+2)}}} \frac{\mu^{-\frac{(s+\frac32)}{2}} 2^{(s+\frac32) k}}{\sqrt{|t|}} + \sum_{2^{k} |t|^{\frac{1}{\beta+2}} \geq \mu^{\frac{1}{2(\beta+2)}}} \frac{\mu^{-\frac{(s+1)}{2}} 2^{(s+\frac{1-\beta}{2}) k}}{|t|}
\]
and the third point follows.

The fourth point can be adapted from the proof of \cite[Lemma 2.12]{Melinand2024} or \cite[Lemma 2.17-(2)]{Melinand2024}.
\end{proof}

Then we provide two high frequency bounds.

\begin{lem}\label{lem:disp2highfreq1}
Let $\Lambda,\lambda,y_{1}>0$, $s \in \R$ and $\alpha \in \R \backslash \{ - 2 \}$. Assume that $\psi$ is a $\mathcal{C}^{3}$ odd function with $|\psi'(y)| \geq \lambda y^{\alpha+1}$ and that $|\psi''(y)| \geq \lambda y^{\alpha}$ for any $y \geq y_{1}$. 
\begin{enumerate}
\item There exists $C>0$ such that for any $t \in \R^{\ast}$, any $\mu>0$ and any $k \in \Z$ be such that $2^{k} \geq 2y_{1}$, we have
\[
\left| I^{s}_{t,x,k} \right| \leq C \frac{\mu^{-\frac{(s+1)}{2}} 2^{(s-\alpha) k}}{|t|}.
\]
\item If $\alpha > s > -2$ or $\alpha <s < -2$, there exists $C>0$ such that for any $t \in \R^{\ast}$ and any $\mu>0$
\[
\sum_{2^{k} \geq 2 y_{1}} \sup_{x \in \R^2} \left| I^{s}_{t,x,k} \right|  \leq C  \frac{\mu^{-\frac{(\alpha+1)(s+2)}{2(\alpha+2)}}}{|t|^{\frac{s+2}{\alpha+2}}}.
\]
\item Furthermore if $\alpha \neq -1$ and $|\psi'(y)| \leq \Lambda y^{\alpha+1}$, $|\psi''(y)| \leq \Lambda y^{\alpha}$ and $|\psi'''(y)| \leq \Lambda y^{\alpha-1}$ for any $y \geq y_{1}$, there exists $C>0$ such that for any $t \in \R^{\ast}$ and any $\mu>0$
\[
\sup_{x \in \R^2} \sum_{2^{k} \geq 2 y_{1}} \left| I^{\alpha}_{t,x,k} \right|  \leq C  \frac{\mu^{-\frac{\alpha+1}{2}}}{|t|}.
\]
\end{enumerate}
\end{lem}

\begin{proof}
The first point is adapted from the proof of \cite[Lemma 2.14]{Melinand2024}. The second and the third points can be adapted from the proof of \cite[Lemma 2.15]{Melinand2024}.
\end{proof}

\begin{lem}\label{lem:disp2highfreq2}
Let $\Lambda,\lambda,y_{1}>0$, $l \in \R^{\ast}$, $s \in \R$ and $\alpha < - 2$. Assume that $\psi$ is a $\mathcal{C}^{2}$ odd function with $|\psi'(y)| \geq \lambda$ and that $|\psi''(y)| \geq \lambda y^{\alpha}$ for any $y \geq y_{1}$. 
\begin{enumerate}
\item There exists $C>0$ such that for any $t \in \R^{\ast}$, any $\mu>0$ and any $k \in \Z$ be such that $2^{k} \geq 2y_{1}$, we have
\[
\left| I^{s}_{t,x,k} \right| \leq C \frac{\mu^{-\frac{(s+1)}{2}} 2^{\frac{1-\alpha}{2} k}}{|t|}.
\]
\item There exists $C>0$ such that for any $p \geq 2$, any $t \in \R^{\ast}$, any $\mu>0$ and any $k \in \Z$ be such that $2^{k} \geq 2 y_{1}$, we have
\[
\left| I^{s}_{t,x,k} \right| \leq C \frac{\mu^{-\frac{(s+2-\frac1p)}{2}} 2^{(s+2-\frac1p) k}}{|t|^{\frac1p}}.
\]
\item If $\frac{\alpha-1}{2} < s < - \frac32$, there exists $C>0$ such that for any $t \in \R^{\ast}$ and any $\mu>0$
\[
\sum_{2^{k} \geq 2 y_{1}} \sup_{x \in \R^2} \left| I^{s}_{t,x,k} \right|  \leq C   \frac{\mu^{-\frac{(\alpha+1)(2s+3)}{4(\alpha+2)}}}{|t|^{\frac12 + \frac{2s+3}{2(\alpha+2)}}}.
\]
\item Furthermore if $\lambda y^{\alpha+1} \leq |\psi'(y)-l| \leq \Lambda y^{\alpha+1}$ for any $y \geq y_{1}$, there exists $C>0$ such that for any $t \in \R^{\ast}$ and any $\mu>0$
\[
\sup_{x \in \R^2} \sum_{2^{k} \geq 2 y_{1}} \left| I^{\frac{\alpha-1}{2}}_{t,x,k} \right|  \leq C  \frac{\mu^{-\frac{\alpha+1}{4}}}{|t|}.
\]
\end{enumerate}
\end{lem}

\begin{proof}
The proof of this result is similar to that of Lemma \ref{lem:disp2dlowfreq}.
\end{proof}

We now consider the intermediate frequencies. The following lemma is in the case where $\psi'$ is nonvanishing.

\begin{lem}\label{lem:disp2intermedfreq1}
Let $y_{0},y_{1} \in \R^{\ast}_{+}$ with $4y_{0} \leq y_{1}$. Let $s \in \R$, $\lambda> 0$ and $p \in \N$ with $p \geq 2$. Assume that $\psi$ is a $\mathcal{C}^{p}$ odd function with $|\psi'| \geq \lambda$ and $\displaystyle \sum_{l=2}^{p} |\psi^{(l)}| \geq \lambda$ on $[y_{0},y_{1}]$. There exists $C>0$ such that for any $t \in \R^{\ast}$ and any $\mu>0$
\[
\sup_{x \in \R^2} \sum_{2 y_{0} \leq 2^{k} \leq \frac{y_{1}}{2}} \left| I^{s}_{t,x,k} \right| \leq C \frac{\mu^{\frac{2-3p-2sp}{4p}}}{|t|^{\frac12+\frac1p}}.
\]
\end{lem}

\begin{proof}
It can be adapted from \cite[Lemma 2.10]{Melinand2024}.
\end{proof}

We then consider the case where $\psi'$ has a zero on $\R$.

\begin{lem}\label{lem:disp2intermedfreq2}
Let $y_{0},y_{1} \in \R^{\ast}_{+}$ with $4y_{0} \leq y_{1}$. Let $s \in \R$, $\lambda> 0$ and $p \in \N$ with $p \geq 2$. Assume that $\psi$ is a $\mathcal{C}^{p}$ odd function with $\displaystyle \sum_{l=1}^{p} |\psi^{(l)}| \geq \lambda$ on $[y_{0},y_{1}]$. There exists $C>0$ such that for any $t \in \R^{\ast}$ and any $\delta>0$
\[
\sup_{x \in \R^2} \sum_{2 y_{0} \leq 2^{k} \leq \frac{y_{1}}{2}} \left| I^{s}_{t,x,k} \right| \leq C \frac{\mu^{-\frac{sp+2p-1}{2p}}}{|t|^{\frac1p}}.
\]
\end{lem}

\begin{proof}
It can be adapted from \cite[Lemma 2.21-(2)]{Melinand2024}.
\end{proof}

\bibliographystyle{acm}

\bibliography{dispersive}

\end{document}